\documentclass[11pt,a4paper]{amsart}
\usepackage{amsmath,amsthm,amsfonts,amscd,amssymb,bbm,enumitem,latexsym,mathrsfs,
mathtools,thmtools,tikz-cd,bm,verbatim}
\usepackage{extpfeil}
\usepackage{hyperref}
\usepackage{cleveref}
\usetikzlibrary{arrows.meta,calc}

\newtheorem{theorem}{Theorem}[section]
\newtheorem{corollary}[theorem]{Corollary}
\newtheorem{lemma}[theorem]{Lemma}
\newtheorem{proposition}[theorem]{Proposition}

\theoremstyle{definition}
\newtheorem{definition}[theorem]{Definition}
\newtheorem{remark}[theorem]{Remark}
\newtheorem{notation}[theorem]{Notation}
\newtheorem{example}[theorem]{Example}

\newtheorem*{definition*}{Definition}

\newcounter{theoremintro}

\newtheorem{theoremi}[theoremintro]{Theorem}
\newtheorem{corollaryi}[theoremintro]{Corollary}

\numberwithin{equation}{section}

\allowdisplaybreaks

\newcommand{\mc}[1]{\mathcal{#1}}
\newcommand{\bb}[1]{\mathbb{#1}}
\def\bh{\mc{B}(\mc{H})}
\def\kh{\mc{K}(\mc{H})}
\def\qh{\mc{Q}(\mc{H})}

\def\dom{\mathrm{dom}}
\def\ran{\mathrm{ran}}

\allowdisplaybreaks
\newcommand\blfootnote[1]{%
  \begingroup
  \renewcommand\thefootnote{}\footnote{#1}%
  \addtocounter{footnote}{-1}%
  \endgroup
}
\title{Cartan subalgebras of the Toeplitz algebra}

\author{Grigoris Kopsacheilis}
\address{Grigoris Kopsacheilis, KU Leuven Department of Mathematics, Celestijnenlaan 200B box 2400, BE-3001 Leuven, Belgium.}
\email{gkopsach@kuleuven.be}
\urladdr{https://sites.google.com/view/gkopsach}

\author{Philipp Sibbel}
\address{Philipp Sibbel, Mathematisches Institut, Fachbereich Mathematik und Informatik der
Universit\"at M\"unster, Einsteinstrasse 62, 48149 M\"unster, Germany.}
\email{philipp.sibbel@uni-muenster.de}

\begin{document}

\begin{abstract}
We study Cartan subalgebras in unital, essential extensions of continuous functions on the circle by the compact operators. If the extension is non-trivial (which applies to the Toeplitz algebra), we show that the spectrum of a Cartan subalgebra therein is the one-point compactification of the natural numbers, and we completely parametrize the conjugacy classes of Cartan subalgebras in such extensions via the near symmetry group on the natural numbers. When the extension is trivial, the spectrum of a Cartan subalgebra is a compactification of the natural numbers with corona homeomorphic to either a circle, a closed arc, or a point, and all these spaces occur as spectra of Cartan subalgebras there.
\end{abstract}

\maketitle

\blfootnote{\noindent GK was funded by the European Union.\ Views and opinions expressed are however those of the author only and do not necessarily reflect those of the EU or the European Research Council.\ Neither the EU nor the ERC can be held responsible for them.}

\vspace{-1.219em}

\section*{Introduction}

\noindent A common theme in operator algebras, dating back to the origins of the field, is studying an algebra of operators by examining its maximal abelian self-adjoint $^\ast$-subalgebras (\emph{masas}). The way a masa is positioned within the ambient algebra varies, and this can be measured by its set of \emph{normalizers}: for a masa $(D\subset A)$ with $A$ a von Neumann algebra, one typically focuses on unitary normalizers $\mc{U}_A(D)\coloneqq \{u\in\mc{U}(A): uDu^\ast=D\}$, while on the side of $\mathrm{C}^\ast$-algebras, the lack of polar decomposition dictates using the larger set $\mc{N}_A(D)\coloneqq \{v\in A: vDv^\ast\cup v^\ast D v\subset D\}$ instead. In this way, a masa $(D\subset A)$ can vary from being \emph{singular}, i.e.\ $\mc{U}_A(D)'' = D$ for a von Neumann algebra or $\mathrm{C}^\ast(\mc{N}_A(D))=D$ for a $\mathrm{C}^\ast$-algebra, to being \emph{regular}, i.e.\ $\mc{U}_A(D)''=A$ or $\mathrm{C}^\ast(\mc{N}_A(D))=A$ respectively. 

While singular masas have been studied more in von Neumann algebras (see \cite{SinclairSmith08} and its references), regular masas have been receiving a lot of attention also in $\mathrm{C}^\ast$-algebras. In fact some special regular masas, namely \emph{Cartan subalgebras}, have a prominent theory: a Cartan subalgebra in a von Neumann algebra is a regular masa that is the image of a faithful normal conditional expectation. This notion, first appearing under a different guise in \cite{Ver71}, was thoroughly studied by Feldman--Moore \cite{FelMoo77i, FelMoo77ii} who showed that every Cartan subalgebra in a separably acting von Neumann algebra arises from a twisted measured equivalence relation. Parallel to these developments, the definition was picked up on the side of $\mathrm{C}^\ast$-algebras by Renault \cite{Renault80}, then further examined by Kumjian \cite{Kum86} and Renault again \cite{Ren08}.

\begin{definition*} (\cite{Kum86, Ren08}).
A sub-$\mathrm{C}^\ast$-algebra $(D\subset A)$ is a \emph{Cartan subalgebra} when it is a regular masa that is non-degenerate (i.e.\ $D$ contains an approximate unit of $A$), and there is a faithful conditional expectation $A\to D$.

If $(D\subset A)$ also has the \emph{extension property}, i.e.\ every character on $D$ extends uniquely to a state on $A$, we say that $(D\subset A)$ is a $\mathrm{C}^\ast$-\emph{diagonal}.
\end{definition*}

The main theorems of \cite{Kum86, Ren08} due to Kumjian and Renault are analogous to that of Feldman--Moore: every Cartan subalgebra (resp.\ $\mathrm{C}^\ast$-diagonal) in a separable $\mathrm{C}^\ast$-algebra arises via a canonical construction from a generalized topological dynamical object, namely a topologically principal (resp.\ principal) groupoid, together with a cohomological datum, namely a twist -- see Subsections~\ref{subsec:groupoids} and \ref{subsec:twists} for a brief account of the terminology, or \cite{SimSzaWil20} for a more detailed treatise. Since then, Cartan subalgebras in $\mathrm{C}^\ast$-algebras have recently been brought under the spotlight due to connections with the intriguing UCT problem \cite{BarLi17,Li20,EvingtonSibbel26b}.

A natural question in this context is to what extent can we describe how many Cartan subalgebras occur in a given algebra up to conjugacy: two pairs $(D_1\subset A_1)$ and $(D_2\subset A_2)$ are said to be \emph{conjugate} and we write $(D_1\subset A_1)\cong (D_2\subset A_2)$ when there is a $^*$-isomorphism $\varphi\colon A_1\to A_2$ such that $\varphi(D_1)=D_2$. On the side of von Neumann algebras, a variety of behaviors has been observed for $\mathrm{II}_1$ factors, ranging from spectacular rigidity results to admitting unclassifiably many conjugacy classes of Cartan subalgebras -- see \cite{Ioana18} for further details and references.

For $\mathrm{C}^\ast$-algebras the problem remains rather difficult, and various well-hidden Cartan subalgebras and $\mathrm{C}^\ast$-diagonals have been discovered in well-studied $\mathrm{C}^\ast$-algebras \cite{Bla90,SibWin24,KopWin26,EvingtonSibbel26, ObermeyerWinter26}. Exceptionally, a remarkable result of Barlak--Raum \cite{BarlakRaum21} (cf.\ \cite{LiRen19}) provides a full description of all Cartan subalgebras in certain subhomogeneous $\mathrm{C}^\ast$-algebras, the so-called \emph{dimension drop algebras}: in prime dimension drop algebras, conjugacy of Cartan subalgebras is equivalent to having homeomorphic spectra, the spectra are described as gluings of intervals, and these are parametrized by congruency classes of rectangular matrices with entries from $\bb{N}$ (for us $0\in\bb{N}$) satisfying a boundary condition.

The motivation of the present paper is to find more cases of $\mathrm{C}^\ast$-algebras whose Cartan subalgebras can be completely described (up to conjugacy) with a natural parametrization, while at the same time demonstrating that, even among familiar type $\mathrm{I}$ $\mathrm{C}^\ast$-algebras, understanding the full structure of their Cartan subalgebras can be a demanding problem. For these purposes we focus on $\mathrm{C}^\ast$-algebras such as the \emph{Toeplitz algebra} $\mc{T}\coloneqq \mathrm{C}^\ast(S)\subset \mc{B}(\ell^2\bb{N})$, where $S\in \mc{B}(\ell^2\bb{N})$ is a unilateral shift. Note that $\mc{T}$ admits a canonical Cartan subalgebra, given by $D = \mathrm{C}^\ast(\{1\}\cup\{1-S^n(S^*)^n:n\in\bb{N}\})$, whose spectrum is $\bb{N}^{(+)}$, the one-point compactification of $\bb{N}$.

It is well-known that $\mc{T}$ is a unital, essential extension of $C(\bb{T})$ by $\mc{K}$ (the compact operators over $\ell^2\bb{N}$), and it is $\mathrm{C}^\ast$-algebras as such that are the subject of the present work; recall that by the celebrated Brown--Douglas--Fillmore (BDF) theorem, these extensions are classified by the Fredholm index (cf.\ Subsection~\ref{subsec:Extensions-and-Fredholm-Index}). Our parametrization is as follows; we elaborate on the parameter space after the statement.

\begin{theoremi}\label{thm-intro:Toeplitz}
Let $0\to\mc{K}\to E\to C(\bb{T})\to0$ be a unital, essential extension with index $n\in\bb{Z}$. The conjugacy classes of Cartan sub-$\mathrm{C}^\ast$-algebras of $E$ with spectrum $\bb{N}^{(+)}$ are completely parametrized by flip balanced conjugacy classes of aperiodic near symmetries on $\mathbb{N}$ with index $\pm n$. 
\end{theoremi}

The group $\mathrm{Sym}^\ast(\bb{N})$ of \emph{near symmetries} on $\bb{N}$ (see \Cref{sec:one-point-cartan-classification}; cf.\ \cite{Wagoner72, Cornulier19}) consists of (classes of) bijections of the form $f\colon A\to B$ where $A,B\subset \bb{N}$ are cofinite, modulo the relation of eventual equality. $\mathrm{Sym}^\ast(\bb{N})$ is a group under natural operations and is equipped with a canonical index map given by measuring the difference between the complements of the domain and range sets of a representative. A near symmetry $[f]$ is \emph{aperiodic} when one (every) representative has, for each $\ell\ge1$, at most finitely many cycles of length $\ell$. Two elements $g,h\in\mathrm{Sym}^\ast(\bb{N})$ are \emph{flip balanced conjugate} when $g=chc^{-1}$ or $g=ch^{-1}c^{-1}$, where $c\in\mathrm{Sym}^\ast(\bb{N})$ is a near symmetry of index zero.

While the parametrization of \Cref{thm-intro:Toeplitz} is stated for Cartan subalgebras with spectrum $\bb{N}^{(+)}$, it turns out that this assumption is redundant when the extension $0\to\mc{K}\to E\to C(\bb{T})\to0$ is non-trivial (i.e.\ the quotient map does not split, cf.\ Subsection~\ref{subsec:Extensions-and-Fredholm-Index}), which is the content of our next result.

\begin{theoremi}\label{thm-intro:spectrum-rigidity}
 Let $0\to\mc{K}\to E\to C(\mathbb{T})\to0$ be a unital, essential and non-trivial extension. Then any Cartan sub-$\mathrm{C}^\ast$-algebra of $E$ has spectrum homeomorphic to $\mathbb{N}^{(+)}$.
\end{theoremi}

Once applied to the Toeplitz algebra $\mc{T}$, the above results and their proofs (which we discuss in the sequel) yield the following corollary.

\begin{corollaryi}\label{cor-intro:Toeplitz-alot}
The Cartan subalgebras of $\mathcal{T}$ all have spectrum $\mathbb{N}^{(+)}$, their conjugacy classes are uncountably many and parametrized by flip balanced conjugacy classes of aperiodic near symmetries on $\bb{N}$ with index $\pm1$. Their twisted groupoid models all have trivial twist, and the groupoids are algebraically (but not topologically) all isomorphic; thus, $\mc{T}$ has no $\mathrm{C}^\ast$-diagonal.
\end{corollaryi}

The Toeplitz algebra therefore exhibits a behavior that is, in a sense, orthogonal to that of dimension drop algebras: there is a unique space appearing as the spectrum of any Cartan subalgebra in $\mc{T}$, and there are uncountably many pairwise non-conjugate Cartan subalgebras with said spectrum.

In a unital essential extension of $C(\bb{T})$ by $\mc{K}$ that is trivial, there are Cartan subalgebras with spectra other than $\bb{N}^{(+)}$, yet compactifications of $\bb{N}$: by a \emph{compactification} of a metrizable space $X_0$ we mean a compact metrizable space $X$ that contains $X_0$ as a dense, open subspace; the \emph{corona} of the compactification is the closed subspace $X\setminus X_0$. By a result going back to E.\ Lorch (cf.\ \cite[Proposition~2.3]{Tsankov06}; see also \cite{Terasawa97}), for any compact metric space $C$ there is a unique (up to homeomorphism) compactification of the discrete space $\bb{N}$ with corona $C$.

\begin{theoremi}\label{thm-intro:trivial-extension}
Let $0\to\mc{K}\to E\to C(\bb{T})\to 0$ be a unital, essential, trivial extension. If $X$ is the compactification of $\bb{N}$ with corona homeomorphic to a circle or a closed arc, there is a Cartan subalgebra $(D\subset E)$ with spectrum $X$. If the corona is a circle, then $(D\subset E)$ can be taken to be a $\mathrm{C}^\ast$-diagonal. 
\end{theoremi}

\subsection*{Methodology and use of AI tools} We approach both Theorems \ref{thm-intro:Toeplitz} and \ref{thm-intro:spectrum-rigidity} by employing Renault's theorem \cite[Theorem~5.9]{Ren08} and studying a topologically principal groupoid $G$ with a twist $\Sigma$ such that $\mathrm{C}^\ast_\mathrm{r}(G,\Sigma)$ forms a unital, essential extension of $C(\bb{T})$ by $\mc{K}$. Using amenability (exactness, in particular) and simplicity of $\mc{K}$, we first show that the discrete pair groupoid\footnote{The \emph{pair groupoid} on a set $X$ is the groupoid $X\times X$ with multiplication $(x,y)\cdot (y,z)=(x,z)$ and inverse $(x,y)^{-1}=(y,x)$ for all $x,y,z\in X$.} on $\bb{N}$ is an open dense subgroupoid of $G$; its complement $H$ (which is a closed subgroupoid of $G$) and the restriction $\Sigma\vert_H$ must satisfy $\mathrm{C}^\ast_\mathrm{r}(H,\Sigma\vert_H)\cong C(\bb{T})$, and thus, roughly speaking, the problem reduces to understanding (a) how $C(\bb{T})$ can be written as a twisted groupoid $\mathrm{C}^\ast$-algebra, and (b) how that groupoid can be \emph{glued} with $\bb{N}\times\bb{N}$ in a topologically compatible way so that its $\mathrm{C}^\ast$-algebra recovers the extension.

Let us ignore the twist momentarily. In the context of \Cref{thm-intro:Toeplitz}, when assuming the Cartan subalgebra has spectrum $\bb{N}^{(+)}$, part (a) simplifies: the unit space $H^{(0)}$ is a single point, hence $H$ is a (necessarily abelian) discrete group and by Pontryagin duality and \cite[Theorem~1]{Scheinberg74} $H\cong\bb{Z}$. As for (b), the topology of $G=(\bb{N}\times\bb{N})\sqcup \bb{Z}$ can be recovered by an open bisection containing the generator $1\in\bb{Z}$, which gives rise to a (representative of a) near symmetry on $\bb{N}$, the index of which recovers the index of the extension, and BDF theory does the rest; thus our parametrization in fact captures all suitable topologies on $(\bb{N}\times\bb{N})\sqcup\bb{Z}$. 

Coming back to the twist, $\Sigma$ must be induced from a $2$-cocycle $\sigma$ (as $G^{(0)}$ is zero-dimensional) and, even though the restrictions $\sigma\vert_{(\bb{N}\times\bb{N})^{(2)}}$ and $\sigma\vert_{\bb{Z}^2}$ are both (continuous) coboundaries, it is not a priori clear that $\sigma$ is a \emph{continuous} coboundary on $G$. Nevertheless, with the description of the topology of $G$ at hand, we prove this with an elementary argument; see \Cref{lem:one-point-groupoid-twist-trivial}.

When no assumption is put on $H^{(0)}$, the fact that $\mathrm{C}^\ast_\mathrm{r}(H,\Sigma\vert_H)\cong C(\bb{T})$ at first only says that $H$ is an abelian group bundle. A result of Renault \cite[Proposition~3.7]{Renault23} (cf.\ \Cref{lem:twisted-groupoid-abelian-C*alg}) then forces $H^{(0)}$ to be the image of $\bb{T}$ under a continuous and \emph{open} surjection; a fact from the theory of continua \cite[Exercise~9.46(e)]{Nadler92} now leads to three cases: $H^{(0)}$ is either a circle, a closed arc, or a point (the latter was already discussed above).

Regarding the case $H^{(0)}\cong\bb{T}$, at a preliminary phase of the project we had already observed that no $\mathrm{C}^\ast$-diagonals exist unless the extension splits: indeed, the existence of a $\mathrm{C}^\ast$-diagonal yields a normal element lifting a generator of $C(\bb{T})$, and as normal operators have Fredholm index zero, the extension must split. In Case~\ref{it:case1} of the proof of \Cref{thm:spectrum-rigidity} we push this argument to work under the weaker assumption $H^{(0)}\cong\bb{T}$.

In the case $H^{(0)}\cong[0,1]$, using abelian group bundle duality \cite{MuhlyRenaultWilliams96, Goehle08}, one spots two examples of group bundles over $[0,1]$ whose groupoid $\mathrm{C}^\ast$-algebra is $C(\bb{T})$ (see Examples~\ref{example:Gpm-bundles-minus}, \ref{example:Gpm-bundles-plus}). As topological spaces, these bundles are disjoint unions of intervals (cf.\ Figures \ref{fig:G-}, \ref{fig:G+}). From this point on we experimented with AI and we developed the following three arguments with the aid of ChatGPT models (the first two with 5.6 Sol, and the third with 6 Astra). First, no other such bundles over $[0,1]$ exist: we prove this in \Cref{prop:only-gpm} using a fact brought to our attention by AI, namely that covering spaces over $(0,1)$ are trivial. Second, ignoring the twist for a moment, the fact that all groups appearing in the only two possible group bundles are $2$-torsion allows us to conclude that if $H^{(0)}\cong[0,1]$ then the extension splits: indeed, the map $C_c(G)\ni f\mapsto[\gamma\mapsto f(\gamma^{-1})]\in C_c(G)$ (the use of which is inspired by \cite{BussSims21}) extends to an anti-$^\ast$-isomorphism of the extension that preserves $\mc{K}$ and induces the identity on the quotient, which is only possible if the extension is trivial (\Cref{prop:anti-iso}). Third, coming back to the twist, an elementary analysis of continuous open surjections $\bb{T}\to[0,1]$ shows that $\Sigma\vert_H$ is trivial (Lemmas \ref{lem:twisted-groupoid-abelian-C*alg} and \ref{lem:cts-open-surjection-circle}~(iii)). At this point, upon combining the structure of the only two possible bundles together with the well-known classification of principal circle bundles via the second $\check{\text{C}}$ech cohomology group, we conclude that $\Sigma$ must be induced by a continuous $2$-cocycle $\sigma$ on $G$ (\Cref{prop:one-dimensional-all-twists-cocycles}), and we have that $\sigma\vert_{(\bb{N}\times\bb{N})^{(2)}}$ and $\sigma\vert_{H^{(2)}}$ are both continuous coboundaries. Finally, the (main) bottleneck in showing that $\sigma$ is in fact a \emph{continuous} coboundary on $G$ is to find open bisections containing each of the (closed in $G$) intervals of $H$ (cf.\ Figures \ref{fig:G-} and \ref{fig:G+}). This is achieved by applying a topological lemma (\Cref{lemma:robot's-input}), stated and proved with an elementary argument by AI, regarding extending a continuous section of a local homeomorphism to a neighborhood of the original section's domain.

\subsection*{Organization of the paper} In Subsections~\ref{subsec:Extensions-and-Fredholm-Index}, \ref{subsec:groupoids} and \ref{subsec:twists} we collect some preliminaries on extensions of $\mathrm{C}^\ast$-algebras, groupoids, twists and their $\mathrm{C}^\ast$-algebras. In \Cref{sec:interval} we study the two group bundles over $[0,1]$ whose $\mathrm{C}^\ast$-algebra is $C(\bb{T})$, and in \Cref{sec:spec-rigidity} we prove Theorems \ref{thm-intro:spectrum-rigidity} and \ref{thm-intro:trivial-extension}. The parametrization of \Cref{thm-intro:Toeplitz} and \Cref{cor-intro:Toeplitz-alot} are proved in \Cref{sec:one-point-cartan-classification}.

\subsection*{Acknowledgements} We are grateful to Aidan Sims for a helpful correspondence regarding \Cref{lem:twisted-groupoid-abelian-C*alg}, and to Shirly Geffen for pointing us to \cite[Chapter~4]{RaeburnWilliams98} that helped us figure out \Cref{prop:one-dimensional-all-twists-cocycles}. During the writing phase of this paper, we learned that Jonathan Taylor independently obtained \Cref{cor:no-diagonals-nontriv} in an ongoing project; we thank him for communicating his work to us. GK would also like to thank Dimitris Makris for an extensive discussion regarding the structure of $\mathrm{Sym}^\ast(\bb{N})$.

GK was supported by the European Research Council under the European Union's Horizon Europe research and innovation programme (ERC grant AMEN-101124789). PS was funded by the Deutsche Forschungsgemeinschaft (DFG, German Research Foundation) under Germany’s Excellence Strategy – EXC 2044/2 – 390685587, Mathematics Münster – Dynamics – Geometry – Structure; and the Deutsche Forschungsgemeinschaft (DFG, German Research Foundation) – Project-ID 427320536 – SFB 1442.

\section{Preliminaries}

\subsection{Extensions and Fredholm index} \label{subsec:Extensions-and-Fredholm-Index}
We refer to \cite{Bla98, Bla06} for the basic theory on extensions and the Fredholm index.
Recall that given $\mathrm{C}^\ast$-algebras $J$ and $B$, an \emph{extension of $B$ by $J$} is a short exact sequence of $\mathrm{C}^\ast$-algebras
\begin{equation}\label{eq:extension}
\begin{tikzcd}
    0\ar[r]&J\ar[r]&E\ar[r,"\pi_E"]&B\ar[r]&0.
\end{tikzcd}
\end{equation}
When there is no confusion, we may also use the term extension to refer to the $\mathrm{C}^\ast$-algebra $E$ in its own right. We say that the extension is unital when $E$ is unital (in which case $B$ and $\pi_E$ are also automatically unital), and we say that the extension is essential when $J$ is essential in $E$ (i.e.\ if $aJ=Ja=\{0\}$ for some $a\in E$, then $a=0$). We say that the extension is \emph{trivial} when \eqref{eq:extension} splits, i.e.\ there is a $^*$-homomorphism $s\colon B\to E$ such that $\pi_E\circ s = \mathrm{id}_B$; otherwise we say that the extension is non-trivial. 

As $J$ is an ideal in $E$, there is a unique $^\ast$-homomorphism $\varrho_E\colon E\to\mc{M}(J)$ into the multiplier algebra of $J$ which extends the identity on $J$. When $J$ is essential in $E$, $\varrho_E$ is injective. Composing with the quotient map $\pi\colon \mc{M}(J)\to\mc{Q}(J)\coloneq \mc{M}(J) / J$ and since $\ker(\pi_E)=J$, we obtain a $^*$-homomorphism $\tau_E\colon B\to\mc{Q}(J)$ satisfying
\begin{equation}\label{eq:busby-inv}
\tau_E\circ\pi_E = \pi\circ \varrho_E,    
\end{equation}
and that is called the \emph{Busby invariant} of the extension. If the extension is unital, then $\varrho_E$ and $\tau_E$ are unital. Also, $\tau_E$ is injective if and only if $J$ is essential in $E$.

Two extensions $0\to J\to E_i\xrightarrow{\pi_{E_i}}B\to 0$ of $B$ by $J$, $i=1,2$, are said to be \emph{strongly equivalent} when there is a unitary $u\in\mc{M}(J)$ such that $\tau_{E_1} = \mathrm{ad}(\pi(u))\circ\tau_{E_2}$, and they are said to be \emph{strongly isomorphic} when $\tau_{E_1}=\tau_{E_2}$ (clearly, strong isomorphism implies strong equivalence).

The following is well-known and can be proved directly (using that the extension is essential), so we omit the details (cf.\ \cite[\S 15.4]{Bla98}). 

\begin{proposition}\label{prop:extensions-index-middle-terms}
Let $0\to J\to E_i\xrightarrow{\pi_{E_i}}B\to0$, $i=1,2$, be two essential extensions of $B$ by $J$. The two extensions are strongly equivalent if and only if there is an isomorphism $E_1\cong E_2$ that restricts to an inner automorphism of $J$, such that the following diagram commutes:
\begin{equation}
    \begin{tikzcd}
        0\ar[r]&J\ar[d,"\cong"]\ar[r]&E_1\ar[d,"\cong"]\ar[r,"\pi_{E_1}"]&B\ar[d, no head] \ar[d, no head, shift left =0.2em]\ar[r]&0\\
        0\ar[r]&J\ar[r]&E_2\ar[r,"\pi_{E_2}"]&B\ar[r]&0.
    \end{tikzcd}
\end{equation}
\end{proposition} 

With $\pi\colon \bh\to \mc{Q}(\mc{H})\coloneqq \bh/\kh$ the quotient map, an operator $a\in\bh$ is called \emph{Fredholm} when $\pi(a)$ is invertible in $\mc{Q}(\mc{H})$. By Atkinson's theorem \cite[Theorem~I.8.3.6]{Bla06}, $a\in\bh$ is Fredholm if and only if its range is closed and $\dim\ker(a)$, $\dim\ker(a^*)$ are both finite. The \emph{Fredholm index} of $a$ is defined as $\mathrm{ind}_\Phi (a)\coloneqq \dim\ker(a) - \dim \ker(a^*)$.
The set $\Phi(\mc{H})$ of Fredholm operators is open in $\bh$, the index map $\mathrm{ind}_\Phi(.)\colon\Phi(\mc{H})\to\bb{Z}$ is continuous (thus locally constant) and invariant under compact perturbations, i.e.\ $\mathrm{ind}_\Phi(a+b)=\mathrm{ind}_\Phi(a)$ for all $b\in\kh$ and $a\in\Phi(\mc{H})$. Moreover, if $a,c \in \Phi(\mc{H})$, then $a^*$ and $ac$ are also Fredholm with $\mathrm{ind}_\Phi(a^*)=-\mathrm{ind}_\Phi(a)$ and $\mathrm{ind}_\Phi(ac)=\mathrm{ind}_\Phi(a) + \mathrm{ind}_\Phi(c)$ (see \cite[I~8.3]{Bla06}).

In this paper we focus on unital, essential extensions $E$ of $C(\bb{T})$ by $\mc{K} = \kh$, where $\mc H$ is a separable infinite-dimensional Hilbert space. 
Since $\mc M(\mc K)=\bh$ and $\varrho_E$ is injective, we will usually identify $E$ with $\varrho_E(E)\subset\bh$.
Under this identification, $\mc K$ is the ideal of compact operators in $\bh$ and the Busby invariant satisfies
$\tau_E(\pi_E(a))=\pi(a)$ for $a\in E$ (where $\pi\colon\bh\to\qh$ is the quotient map onto the Calkin algebra $\qh$).

Let $0\to\mc{K}\to E\xrightarrow{\pi_E}C(\bb{T})\to0$ be such an extension and let $z\in C(\bb{T})$ denote the identity map $z(\zeta)=\zeta$. Then, there is a partial isometry $v\in E$ with $\pi_E(v)=z$.\footnote{Choose any lift $a\in E$ of $z$. By definition $a$ is Fredholm and hence has closed range, so $0$ is isolated in $\{0\}\cup\sigma(|a|)$.
Define $g\in C_0(\sigma(|a|))$ by $g(0)=0$ and $g(t)=t^{-1}$ for $t>0$ and note that if $a=v|a|$ is the polar decomposition of $a$ in $\bh$, then $v=ag(|a|)$ and so $v\in E$. Now $\pi_E(|a|) = 1$ and thus $\pi_E(v)=z$.}
For any partial isometry $v$ lifting $z$, the projections $1-v^*v$ and $1-vv^*$ have finite rank, and moreover
\begin{equation*}
    \ker v=(1-v^*v)\mc H \quad \text{and}\quad     \ker v^*= (1-vv^*)\mc H,
\end{equation*}
and so $v$ is a Fredholm operator with
\begin{equation*}
    \mathrm{ind}_\Phi(v) =\mathrm{rank}(1-v^*v)-\mathrm{rank}(1-vv^*).
\end{equation*}
Any two lifts of $z$ differ by a compact operator, so this integer is independent of $v$. We call it the \emph{index} of the extension and denote it by $\mathrm{ind}(E)$ (with a slight abuse of notation).

Recall that an operator $T\in\bh$ is called \emph{essentially normal} if $\pi(T)$ is normal in $\qh$, i.e.\ $\pi(T)^*\pi(T)=\pi(T)\pi(T)^*$, and the \emph{essential spectrum} is
$\sigma_{\mathrm{ess}}(T)\coloneqq \sigma(\pi(T))$. We use the following form of the celebrated Brown--Douglas--Fillmore Theorem (see \cite[Corollary~II.8.4.37]{Bla06}).

\begin{theorem}[Brown--Douglas--Fillmore]\label{thm:BDF-Theorem}
Let $T_1,T_2\in\bh$ be essentially normal operators with the same essential spectrum $X\coloneqq \sigma(\pi(T_1))=\sigma(\pi(T_2)).$
Then there is a unitary $u\in\bh$ such that
$T_1-uT_2u^*\in\kh$ if and only if $\mathrm{ind}_\Phi(T_1-\lambda 1_{\bh}) = \mathrm{ind}_\Phi(T_2-\lambda1_{\bh})$ for every $\lambda\in\bb C\setminus X.$
\end{theorem}

The next proposition is a consequence of this theorem.

\begin{proposition}\label{prop:bdf}
Let $0\to\mc{K}\to E_i\xrightarrow{\pi_{E_i}}C(\bb{T})\to0$, $i=1,2$, be unital, essential extensions. Then these are strongly equivalent if and only if
\begin{equation}\label{eq:extensions-equal-index}
    \mathrm{ind}(E_1)=\mathrm{ind}(E_2).
\end{equation}
\end{proposition}
\begin{proof}
With $\pi\colon \bh \to \qh$ the quotient map, let $v_i\in E_i$ be partial isometries lifting $z$, so $\pi(v_i)=\tau_{E_i}(z)$ for $i=1,2$. Since $\tau_{E_i}$ are injective, $\sigma_\mathrm{ess}(v_i)=\bb{T}$. For $\lambda \notin \bb T$, $v_i-\lambda1_{\bh}$ is Fredholm. The index function is constant on each of the two connected components of $\bb C\setminus\bb T$.
On the open unit disk, it equals $\mathrm{ind}(E_i)$, while on the unbounded component it is zero since $v_i-\lambda1_{\bh}$ is invertible for sufficiently large $|\lambda|$. Thus if \eqref{eq:extensions-equal-index} holds we can apply \Cref{thm:BDF-Theorem} to obtain a unitary $u\in \bh$ such that $v_1-uv_2u^*\in\mc{K}$ and so $\tau_{E_1}(z)=\pi(u)\tau_{E_2}(z)\pi(u)^*$. Since $C(\bb{T})$ is generated by $z$, the extensions are strongly equivalent.

Conversely, by strong equivalence, there is a unitary $u\in\bh$ such that $v_1-uv_2u^*\in\kh$. Invariance of the Fredholm index under compact perturbations and unitary conjugation then yields $\mathrm{ind}_\Phi(v_1)=\mathrm{ind}_\Phi(v_2)$ and therefore \eqref{eq:extensions-equal-index}.
\end{proof}

\begin{remark}\label{rmk:trivial-extension}
A unital, essential extension $0\to\mc{K}\to E\xrightarrow{\pi_E}C(\bb{T})\to0$ is trivial if and only if $\mathrm{ind}(E)=0$. Indeed, if the extension is trivial let $s\colon C(\bb{T})\to E$ be a $^*$-homomorphism such that $\pi_E\circ s=\mathrm{id}_{C(\bb{T})}$. Then $v\coloneqq s(z)+1-s(1)$ is a unitary lift of $z$ and in particular, $\mathrm{ind}(E)=0$. Conversely, if $\mathrm{ind}(E)=0$ and $v\in E$ is a partial-isometry lifting $z$, the finite-rank projections $p=1-v^*v$ and $q=1-vv^*$ have the same rank, hence there is a finite-rank partial isometry $w\in\mc{K}$ with $w^*w=p$ and $ww^*=q$.
The initial and final spaces of $w$ are orthogonal to those of $v$, so $u\coloneqq v+w$ is a unitary and moreover $\pi_E(u)=z$. Continuous functional calculus $C(\bb{T})\ni f\mapsto f(u) \in E$ gives a $^*$-homomorphism splitting $\pi_E$.
\end{remark}

\begin{definition}\label{def:winding-number}
For a unitary $u\in C(\bb{T})$ its \emph{winding number} $\mathrm{wind}(u)$ is defined as follows: since $u$ is a continuous map $u\colon\bb{T}\to\bb{T}$ there is a continuous function $f\colon[0,1]\to\bb{R}$ such that $u(e^{2\pi it})=e^{2\pi if(t)}$ for all $t\in[0,1]$. We set $\mathrm{wind}(u)\coloneqq f(1)-f(0)\in \bb{Z}$ (this is independent of $f$, cf.\ \cite[Example~8.3.2]{RordamLarsenLaustsen00}).    
\end{definition}

\begin{proposition}\label{prop:fredholm-index-lifts}
Let $0\to\mc{K}\to E\xrightarrow{\pi_E}C(\bb{T})\to0$ be a unital, essential extension. If $u\in C(\bb{T})$ is a unitary and $a\in E$ is a lift of $u$, then $a$ is a Fredholm operator with index
\begin{equation}
\mathrm{ind}_\Phi(a)
 =\mathrm{wind}(u) \cdot \mathrm{ind}(E).    
\end{equation}
\end{proposition}

\begin{proof}
Let $\pi\colon \bh \to \qh$ be the quotient map. Since $\pi(a)=\tau_E(u)$ is unitary in $\qh$, $a$ is Fredholm. Set $k\coloneqq\mathrm{wind}(u)$ and let $f\colon[0,1] \to \bb R$ be such that $u(e^{2\pi it})=e^{2\pi if(t)}$. Since $f(1)-f(0)=k$, the function $h\colon \bb{T}\to\bb{R}$ given by $h(e^{2\pi it})\coloneqq 2\pi (f(t)-kt)$ for $t\in[0,1]$ is well-defined and continuous. It follows that $u=z^k e^{ih}$ where $z=\mathrm{id}_\mathbb T\in C(\bb{T})$. Choose a self-adjoint lift $h^\prime \in E$ of $h$, and let $v\in E$ be a partial-isometry lift of $z$. Put
    \[
    v_k\coloneqq
    \begin{cases}
        v^k,&k>0,\\
        1,&k=0,\\
        (v^*)^{-k},&k<0.
    \end{cases}
    \]
    Then $b\coloneqq v_k e^{ih^\prime}$ lifts $u$
    and thus $a-b\in\mc K$.
    Since $e^{ih^\prime}$ is unitary, it has Fredholm index zero. The elementary properties of the Fredholm index now give $\mathrm{ind}_\Phi(a)=\mathrm{ind}_\Phi(b)=\mathrm{ind}_\Phi(v_k)=k\cdot \mathrm{ind}_\Phi(v)=k\cdot \mathrm{ind}(E)$.
\end{proof}

\subsection{Groupoids and their \texorpdfstring{$\mathrm{C}^\ast$}{C*}-algebras}\label{subsec:groupoids} For the basic definitions and terminology in groupoid theory, we refer the reader to \cite[Part~II]{SimSzaWil20}. For a groupoid $G$, we denote its unit space by $G^{(0)}$, the set of composable pairs by $G^{(2)}$, and the source and range maps by $\mathsf{s,r}\colon G\to G^{(0)}$ respectively. For $x\in G^{(0)}$, we denote by $G^x$ the range fiber $\{\gamma\in G: \mathsf{r}(\gamma)=x\}$ at $x$, and by $G_x$ the source fiber at $x$. In this paper, we consider topological groupoids (i.e.\ groupoids with topologies that make their multiplication and inverse maps continuous), but at times we also consider algebraic groupoids (i.e.\ groupoids with no specified topology). A topological groupoid is \emph{{\'e}tale} when $\mathsf{s}$ and $\mathsf{r}$ are local homeomorphisms. A topological groupoid $G$ is said to have \emph{continuous Haar system} \cite[Definition~1.19]{Williams19} when there exists a collection $\{\lambda^x\}_{x\in G^{(0)}}$ of Radon measures on $G$ such that
\begin{enumerate}
    \item each $\lambda^x$ has support $G^x$,
    \item for $f\in C_c(G)$, the map $G^{(0)}\ni x\mapsto\int_Gf(\gamma)d\lambda^x(\gamma)$ is continuous,
    \item for $f\in C_c(G)$ and $\gamma\in G$, we have that 
    \begin{equation}
    \int_Gf(\gamma\eta)d\lambda^{\mathsf{s}(\gamma)}(\eta)=\int_G f(\eta)d\lambda^{\mathsf{r}(\gamma)}(\eta).        
    \end{equation}
\end{enumerate}
Every locally compact, Hausdorff, {\'e}tale groupoid has continuous Haar system, by considering the counting measure on each range fiber $G^x$: that $\mathsf{r}$ is a local homeomorphism ensures that condition (ii) is satisfied.

The \emph{reduced} and \emph{full groupoid $\mathrm{C}^\ast$-algebras} associated to a locally compact, Hausdorff groupoid $G$ with Haar system $\{\lambda^x\}_{x\in G^{(0)}}$ will be denoted by $\mathrm{C}^\ast_\mathrm{r}(G)$ and $\mathrm{C}^\ast(G)$ respectively -- see \cite[Section~1.4]{Williams19} for the details of this construction (also cf.\ \cite{SimSzaWil20} for the {\'e}tale case\footnote{In this paper we are mostly concerned with $\mathrm{C}^\ast$-algebras of (twisted) {\'e}tale groupoids; however, we make an exceptional use of the $\mathrm{C}^\ast$-algebra of a non-{\'e}tale groupoid in the proof of \Cref{lem:twisted-groupoid-abelian-C*alg}.}); in particular recall that these are both completions of $C_c(G)$ as a $^*$-algebra with multiplication 
\begin{equation}\label{eq:convolution-formula}
    (f*g)(\gamma) =\int_G f(\gamma \eta)\cdot g(\eta^{-1})d\lambda^{\mathsf{s}(\gamma)}(\eta),\quad f,g\in C_c(G), \; \gamma\in G
\end{equation}
and involution 
\begin{equation}\label{eq:involution-formula}
    f^*(\gamma)=\overline{f(\gamma^{-1})},\quad f\in C_c(G),\; \gamma\in G.
\end{equation}
If $G$ is {\'e}tale, $G^{(0)}$ is an open subset of $G$ and so there is a natural embedding $C_c(G^{(0)})\subset C_c(G)$, and this extends to an embedding $C_0(G^{(0)})\subset\mathrm{C}^\ast_\mathrm{r}(G)$. We refer to that sub-$\mathrm{C}^\ast$-algebra as the \emph{canonical copy} of $C_0(G^{(0)})$ in $\mathrm{C}^\ast_\mathrm{r}(G)$.

A \emph{group bundle} is a groupoid where $\mathsf{s}=\mathsf{r}$ (we refer to the source/range map as the \emph{bundle map}). We say that a group bundle is \emph{abelian} when each fiber is an abelian group. When $G$ is a second countable, locally compact, Hausdorff, abelian group bundle with continuous Haar system, then its \emph{dual bundle} $\hat{G}$ is the group bundle that algebraically is the bundle $\bigsqcup_{x\in G^{(0)}}\widehat{G_x}$ (where $\widehat{G_x}$ denotes the Pontryagin dual group of the locally compact, abelian group $G_x$ endowed with the subspace topology of $G$), and it is topologized by declaring that a net $(\chi_i)_{i\in I}\subset\hat{G}$ with $\chi_i\in\widehat{G_{x_i}}$ converges to $\chi\in\widehat{G_x}$ if and only if $x_i\to x$ in $G^{(0)}$ and, whenever $g_i\in G_{x_i}$ and $g\in G_x$ are such that $g_i\to g$ in $G$, then $\chi_i(g_i)\to \chi(g)$. In this way $\hat{G}$ is a second countable, locally compact, Hausdorff, abelian group bundle, and each fiber $(\hat{G})_x$ is (as a topological group) the Pontryagin dual $\widehat{G_x}$. By \cite[p.\ 3630-3631]{MuhlyRenaultWilliams96} (see also \cite{Goehle08} for a more detailed exposition), the Gelfand spectrum of $\mathrm{C}^\ast(G)$ (which is commutative) is homeomorphic as a topological space to $\hat{G}$.

\subsection{Twists over \texorpdfstring{{\'e}}{e}tale groupoids and their \texorpdfstring{$\mathrm{C}^\ast$}{C*}-algebras}\label{subsec:twists}

A \emph{twist} over a locally compact, Hausdorff, {\'e}tale groupoid $G$ is a topological groupoid $\Sigma$ equipped with continuous groupoid homomorphisms
\begin{equation}\label{eq:twist-def}
    \begin{tikzcd}
        G^{(0)}\times\bb{T}\ar[r, hook, "\iota"]&\Sigma\ar[r,two heads, "q"]&G
    \end{tikzcd}
\end{equation}
such that $\iota(\{x\}\times\bb{T})=q^{-1}(x)$ for all $x\in G^{(0)}$ and $\Sigma^{(0)}=\iota(G^{(0)}\times\{1\})$ (and so we identify $\Sigma^{(0)}$ with $G^{(0)}$ via $q\vert_{\Sigma^{(0)}}$), further satisfying
\begin{enumerate}[label=(\roman*)]
    \item\label{it:centrality-twist-def} $\iota(\mathsf{r}(\sigma),\zeta)\cdot\sigma=\sigma\cdot\iota(\mathsf{s}(\sigma),\zeta)$ for all $\sigma\in\Sigma$ and $\zeta\in\bb{T}$ (we write $\zeta\cdot \sigma$ and $\sigma\cdot\zeta$ as shorthand for the two sides of the equation respectively),
    \item\label{it:locally-trivial-circle-bundle} $\Sigma$ is a locally trivial circle bundle: for each $\gamma\in G$ there is an open neighborhood $U\subset G$ of $\gamma$ and a continuous $S\colon U\to \Sigma$ such that
    \begin{enumerate}[label=(\alph*)]
        \item $q\circ S=\mathrm{id}_U$,
        \item the map $U\times\bb{T}\ni(\beta,\zeta)\longmapsto\zeta \cdot S(\beta) \in q^{-1}(U)$ is a homeomorphism.
    \end{enumerate}
    
\end{enumerate}
If $q$ admits a continuous and homomorphic section, we say that $\Sigma$ is \emph{trivial}. 

Observe that if $\sigma_1,\sigma_2\in\Sigma$ satisfy $q(\sigma_1)=q(\sigma_2)$, there is a unique $\zeta\in\bb{T}$ such that $\zeta\cdot\sigma_1=\sigma_2$ (cf.\ \cite[Lemma~11.1.3]{SimSzaWil20}) and each fiber $q^{-1}(\gamma)$ is homeomorphic to $\bb{T}$. For each $x\in G^{(0)}=\Sigma^{(0)}$, let $G^x\ni\gamma\mapsto\tilde{\gamma}\in\Sigma^x$ be a set-theoretic section of $q\vert_{\Sigma^x}$, and let $\lambda_\bb{T}$ denote the normalized Lebesgue measure on $\bb{T}$. We define a measure $\lambda^x$ on $\Sigma$ as
\begin{equation}\label{eq:haar-system-on-twist}
    \lambda^x(E)\coloneqq \sum_{\gamma\in G^x}\lambda_\bb{T}(\{\zeta\in\bb{T}:\zeta\cdot\tilde{\gamma}\in E\}),\quad E\subset\Sigma\text{ is Borel}.
\end{equation}
Since $\lambda_\bb{T}$ is rotation invariant, our earlier observation makes our definition of $\lambda^x$ independent of the choice of a section of $q\vert_{\Sigma^x}$. Clearly each $\lambda^x$ is supported on $\Sigma^x$ and in fact, $\{\lambda^x\}_{x\in \Sigma^{(0)}}$ is a continuous Haar system on $\Sigma$ (cf.\ \cite[Lemma~2.4]{Courtneyetal24}).

The \emph{reduced twisted groupoid $\mathrm{C}^\ast$-algebra} associated to $(G,\Sigma)$ is denoted by $\mathrm{C}^\ast_\mathrm{r}(G,\Sigma)$ -- see \cite[Remark~2.3]{BarLi17} or \cite[Section~4]{Ren08} for details. In particular, it is a completion of 
\begin{equation}\label{eq:barz-equivariant-subalg}
C_c(G,\Sigma) \coloneqq \{ f\in C_c(\Sigma): f(\zeta\cdot \sigma)=\bar\zeta\cdot f(\sigma)\text{ for all }\sigma\in\Sigma,\; \zeta\in\bb{T}\}
\end{equation}
seen as a sub-$^*$-algebra of $C_c(\Sigma)$ with multiplication and involution defined as in \eqref{eq:convolution-formula} and \eqref{eq:involution-formula} (with respect to the continuous Haar system $\{\lambda^x\}_{x\in\Sigma^{(0)}}$ defined in \eqref{eq:haar-system-on-twist}). 

We have a canonical embedding $C_c(G^{(0)})\subset C_c(G,\Sigma)$, $f\mapsto \dot{f}$, where $\dot{f}$ is the map supported in $\iota(G^{(0)}\times\bb{T})\subset\Sigma$ and satisfying
\begin{equation}
    \dot{f}(\iota(x,\zeta))\coloneqq \bar\zeta f(x),\quad x\in G^{(0)},\; \zeta\in\bb{T}.
\end{equation}
This extends to an embedding $C_0(G^{(0)})\subset\mathrm{C}^\ast_\mathrm{r}(G,\Sigma)$, which we refer to as the \emph{canonical copy} of $C_0(G^{(0)})$ in $\mathrm{C}^\ast_\mathrm{r}(G,\Sigma)$. When $\Sigma$ is trivial, there is a natural conjugacy $(C_0(G^{(0)})\subset \mathrm{C}^\ast_\mathrm{r}(G))\cong(C_0(G^{(0)})\subset\mathrm{C}^\ast_\mathrm{r}(G,\Sigma))$ for the canonical copies, satisfying $C_c(G,\Sigma)\ni f\mapsto f\circ c\in C_c(G)$ where $c\colon G\to\Sigma$ is any continuous homomorphic section for $q$ \cite[Remark~11.1.12]{SimSzaWil20}.

A subset $U\subset G^{(0)}$ is called \emph{invariant} when $\mathsf{s}(\gamma)\in U\iff \mathsf{r}(\gamma)\in U$ holds for all $\gamma\in G$. In this case, we denote by $G\vert_U$ the subgroupoid of $G$ consisting of all $\gamma\in G$ with $\mathsf{s}(\gamma)\in U$. If $G$ is a topological groupoid and $U$ is open (resp.\ closed) in $G^{(0)}$, then $G\vert_U$ is open (resp.\ closed) in $G$. In both these cases, when $G$ is {\'e}tale, then so is $G\vert_U$. When $\Sigma$ is a twist on $G$, then $\Sigma\vert_U\coloneqq q^{-1}(G\vert_U)$ is a twist on $G\vert_U$. If $G$ is  locally compact Hausdorff, {\'e}tale, $\Sigma$ is locally compact, Hausdorff and $U$ is open and invariant, then $C_c(G\vert_U)$ (resp.\ $C_c(G\vert_U,\Sigma\vert_U)$) embeds canonically as an (algebraic) ideal in the $^*$-algebra $C_c(G)$ (resp.\ $C_c(G,\Sigma)$), and this extends to an ideal-embedding of $\mathrm{C}^\ast$-algebras $\mathrm{C}^\ast_\mathrm{r}(G\vert_U)\subset\mathrm{C}^\ast_\mathrm{r}(G)$ (resp.\ $\mathrm{C}^\ast_\mathrm{r}(G\vert_U,\Sigma\vert_U)\subset\mathrm{C}^\ast_\mathrm{r}(G,\Sigma)$), see \cite[Theorem~10.3.3]{SimSzaWil20} and \cite[Section 5 (i)]{BrownFullerPittsReznikoff24}.

\subsection{Continuous 2-cocycles}

A \emph{continuous $2$-cocycle} on $G$ is a continuous map $\sigma \colon G^{(2)}\to \bb{T}$ satisfying the cocycle identity
\begin{equation}\label{eq:cocycle-id}
    \sigma(\alpha,\beta)\sigma(\alpha\beta,\gamma)=\sigma(\alpha,\beta\gamma)\sigma(\beta,\gamma)
\end{equation}
for all composable triples. We say that $\sigma$ is \emph{normalized} when $\sigma(\mathsf{r}(\gamma),\gamma)=\sigma(\gamma,\mathsf{s}(\gamma))=1$ for all $\gamma\in G$. We write $Z^2_{\mathrm{cts}}(G,\bb{T})$ for the set of continuous, normalized $2$-cocycles on $G$. For a continuous map $b\colon G\to\bb{T}$, we define $\partial b\colon G^{(2)}\to\bb{T}$ as
\begin{equation}\label{eq:def-cobdry}
    \partial b(\alpha,\beta)\coloneqq \frac{b(\alpha)\cdot b(\beta)}{b(\alpha\beta)},\quad (\alpha,\beta)\in G^{(2)}
\end{equation}
and note that $\partial b$ is a continuous $2$-cocycle. If moreover $b=1$ on $G^{(0)}$, then $\partial b$ is normalized. We say that $\sigma\in Z^2_\mathrm{cts}(G,\bb{T})$ is a \emph{continuous coboundary} when there is a continuous $b\colon G\to\bb{T}$ with $b=1$ on $G^{(0)}$ such that $\sigma=\partial b$ and we write $B^2_{\mathrm{cts}}(G,\bb{T})$ for the subset of $Z^2_{\mathrm{cts}}(G,\bb{T})$ of continuous coboundaries. $Z^2_{\mathrm{cts}}(G,\bb{T})$ is an abelian group with pointwise multiplication and $B^2_{\mathrm{cts}}(G,\bb{T})$ is a subgroup. We denote by $H^2_\mathrm{cts}(G,\bb{T})$ the quotient group $Z^2_\mathrm{cts}(G,\bb{T})/B^2_\mathrm{cts}(G,\bb{T})$. 

Every $\sigma\in Z^2_\mathrm{cts}(G,\bb{T})$ induces a twist $\Sigma_\sigma$ on $G$, and $\Sigma_\sigma$ is trivial if and only if $[\sigma]=0$ in $H^2_\mathrm{cts}(G,\bb{T})$ \cite[Example~11.1.5, Remark~11.1.6]{SimSzaWil20}. Not all twists are induced by $2$-cocycles; in fact, a locally compact, Hausdorff twist $\Sigma$ over a locally compact, Hausdorff, {\'e}tale groupoid $G$ is induced by a $\sigma\in Z^2_\mathrm{cts}(G,\bb{T})$ if and only if the map $q$ of \eqref{eq:twist-def} admits a continuous (not necessarily groupoid-homomorphic!) section $G\to \Sigma$ \cite[Proposition~2.9]{Armstrong22}.

A locally compact, Hausdorff twist $\Sigma$ over a locally compact, Hausdorff, {\'e}tale groupoid $G$ is a \emph{principal circle bundle} in the sense of \cite[\S 1.3.5]{LeeRaymond10}: indeed, as discussed right before \eqref{eq:haar-system-on-twist}, $q^{-1}(\gamma)$ is homeomorphic to $\bb{T}$ for all $\gamma\in G$ and $\bb{T}$ naturally acts (freely and transitively) on the fiber $q^{-1}(\gamma)$ by rotation. The following proposition is well-known if one views a twist as a principal circle bundle, and it will be useful for us in the sequel. For the definition of covering dimension, see \cite[Chapter~3]{Engelking78}.

\begin{proposition}\label{prop:one-dimensional-all-twists-cocycles}
Let $G$ be a second countable, locally compact, Hausdorff, {\'e}tale groupoid. If $G$ has covering dimension at most 1 and $\Sigma$ is a locally compact, Hausdorff twist on $G$, then $\Sigma$ is induced by a continuous $2$-cocycle.  
\end{proposition}

\begin{proof}
We show that the homomorphism $q\colon \Sigma\twoheadrightarrow G$ as in \eqref{eq:twist-def} has a continuous section $G\to \Sigma$. It suffices to see that as a principal circle bundle over $G$ (viewed merely as a topological space), $\Sigma$ is equivalent\footnote{For principal $\bb{T}$-bundles $\pi\colon E\to X$ and $\pi'\colon E'\to X$, a continuous $\bb{T}$-equivariant map $f\colon E\to E'$ induces a continuous map $\bar f\colon X\to X$ such that $\bar f\circ\pi=\pi'\circ f$. We say the bundles are \emph{equivalent} when $\bar f=\mathrm{id}_X$ \cite[\S 1.3.7]{LeeRaymond10}.} to the trivial principal $\bb{T}$-bundle $G\times\bb{T}\twoheadrightarrow G$ (with $\zeta\cdot(g,\tau)=(g,\zeta\tau)$): indeed, the trivial bundle admits a continuous section, and this property is retained through bundle equivalence. By \cite[\S 1.4.4, p.\ 10, case $k=1$]{LeeRaymond10}, and since $G$ is metrizable by Urysohn's metrization theorem (thus paracompact), principal circle bundles over $G$ are classified up to bundle equivalence by the second \v{C}ech cohomology group $\check{H}^2(G,\bb{Z})$  (see \cite[p.\ 257]{Hatcher02} for its definition). At the same time, it is clear by definition that $\check{H}^2(\cdot,\bb{Z})=0$ for a paracompact space of covering dimension at most $1$, since every open cover has a refinement whose nerve \cite[p.\ 256]{Hatcher02} is an at most $1$-simplicial complex (cf.\ \cite[Theorem~3.2.1]{Engelking78}). Thus $\Sigma$ is equivalent to the trivial circle bundle over $G$.
\end{proof}

\section{Group bundles over an interval and triviality of twists}\label{sec:interval}

\begin{lemma}\label{lem:twisted-groupoid-abelian-C*alg}
Let $G$ be a second countable, locally compact, Hausdorff, {\'e}tale groupoid with compact unit space, and let $\Sigma$ be a locally compact, Hausdorff twist over $G$. Assume that $\mathrm{C}^\ast_\mathrm{r}(G,\Sigma)$ is abelian with Gelfand spectrum $Z$. Then, the Gelfand map $h\colon Z\to G^{(0)}$ of the canonical inclusion $(C(G^{(0)})\subset \mathrm{C}^\ast_\mathrm{r}(G,\Sigma))$ is open. If moreover $h$ has a continuous section, then $\Sigma$ is trivial.
\end{lemma}

\begin{proof}
Let $\iota$, $q$ be the twist maps as in \eqref{eq:twist-def}. First note that commutativity of $\mathrm{C}^\ast_\mathrm{r}(G,\Sigma)$ implies that both $G$ and $\Sigma$ are abelian group bundles over their common compact unit space $\Sigma^{(0)}=G^{(0)}\eqqcolon X$, as it follows by inspecting the convolution formula and an application of Urysohn's lemma. By \cite[Proposition~3.5]{Renault23}, dualizing in \eqref{eq:twist-def} we obtain an extension 
\begin{equation}
\begin{tikzcd}    \hat{G}\ar[r, hook, "\hat{q}"]&\hat{\Sigma}\ar[r,two heads, "\hat{\iota}"]&X\times\bb{Z}    
\end{tikzcd}
\end{equation}
and -- upon observing that $G$ is amenable by \cite[Theorem~5.4]{Takeishi14} and thus $\mathrm{C}^\ast_\mathrm{r}(G,\Sigma)\cong \mathrm{C}^\ast(G,\Sigma)$ canonically by \cite[Theorem~1]{SimsWilliams13} -- \cite[Proposition~3.7]{Renault23} identifies the Gelfand spectrum $Z\coloneqq \Omega(\mathrm{C}^\ast_\mathrm{r}(G,\Sigma))$ of $\mathrm{C}^\ast_\mathrm{r}(G,\Sigma)$ with the clopen subset $\hat{\iota}^{-1}(X\times\{1\})$ of $\hat{\Sigma}$. If $\mathsf{s}\colon \hat{\Sigma}\to X$ is the bundle map of $\hat{\Sigma}$, then $\mathsf{s}$ is an open continuous surjection, where openness of $\mathsf{s}$ follows from \cite[Lemma~1.3]{Renault91}. Indeed, since $G$ is locally compact, Hausdorff and {\'e}tale and $\Sigma$ is a twist over $G$, the abelian bundle $\Sigma$ has a continuous Haar system (cf.\ \eqref{eq:haar-system-on-twist}), and by \cite{Renault21} we have that the dual bundle $\hat{\Sigma}$ also has a continuous Haar system; finally \cite[Lemma~1.3]{Renault91} is applicable since locally compact, Hausdorff groupoids are locally conditionally compact in the sense of \cite[p.\ 5]{Renault91}.
Let $h$ be the map $\mathsf{s}\vert_Z\colon Z\to X$, and note that since $Z$ is an open subset of $\hat{\Sigma}$, $h$ is a (continuous) open map. We also note that $h$ is surjective, since for each $x\in X$ one can pick any character $\chi\in\hat{\Sigma}$ with $\hat{\iota}(\chi)=(x,1)$ (as $\hat{\iota}$ is surjective). To finish the proof of the first statement, it suffices to show that for $f\in C(X)$, under the Gelfand isomorphism $\mathrm{C}^\ast_\mathrm{r}(G,\Sigma)\cong C(Z)$, the element $f\circ h\in C(Z)$ is identified with $\dot{f} \in \mathrm{C}^\ast_\mathrm{r}(G,\Sigma)$. To that end, we examine more carefully the identification of $Z$ with $\hat{\iota}^{-1}(X\times\{1\})$ given in the proof of \cite[Proposition~3.7]{Renault23}: as mentioned there, $\mathrm{C}^\ast_\mathrm{r}(G,\Sigma)$ is a quotient of $\mathrm{C}^\ast(\Sigma)$ and in this way, $Z$ is identified with the subset of $\Omega(\mathrm{C}^\ast(\Sigma))$ consisting of those characters $\mathrm{C}^\ast(\Sigma)\to\bb{C}$ that factor through the quotient $^*$-homomorphism. We recall that $\hat{\Sigma}\cong \Omega(\mathrm{C}^\ast(\Sigma))$ (by \cite{Goehle08}; note that $\Sigma$ must also be second countable since $G$ is, due to \ref{it:locally-trivial-circle-bundle}) with a homeomorphism satisfying $\hat{\Sigma}_x\ni\chi\mapsto\omega_\chi\in\Omega(\mathrm{C}^\ast(\Sigma))$ (for all $x\in X$) where $\omega_\chi$ is the unique character on $\mathrm{C}^\ast(\Sigma)$ satisfying
\begin{equation}\label{eq:omega-characters}
\omega_\chi(F)=\int_{\Sigma_x}F(\sigma)\chi(\sigma) d\lambda^x(\sigma),\quad F\in C_c(\Sigma)  
\end{equation}
(where $\{\lambda^x\}_{x\in X}$ is the continuous Haar system of $\Sigma$ described in \eqref{eq:haar-system-on-twist}). In order to complete the proof, we need to show that 
\begin{equation}
\omega_\chi(\dot{f})=(f\circ h)(\chi),\quad f\in C(X),\; \chi\in\hat{\iota}^{-1}(X\times\{1\}).    
\end{equation}
Let $f\in C(X)$ and $\chi\in\hat\iota^{-1}(X\times\{1\})$, so let $x\in X$ be such that $\hat{\iota}(\chi)=(x,1)$. In other words (since $1\in\bb{Z}$ is viewed as the character $\mathrm{id}_\bb{T}$ on $\bb{T})$, we have
\begin{equation}
\chi\circ\iota(x,\zeta)=\zeta,\quad \zeta\in\bb{T}.    
\end{equation}
In particular, $\chi$ is a character on $\Sigma_x$, so $h(\chi)=x$ and so, $(f\circ h)(\chi)=f(x)$. Now, since $\dot{f}\in C_c(G,\Sigma)\subset C_c(\Sigma)$, we have that
\begin{align*}
    \omega_\chi(\dot{f}) &= \int_{\Sigma_x}\dot{f}(\sigma)\chi(\sigma)d\lambda^x(\sigma)\\
    &=\int_{\iota(\{x\}\times\bb{T})}\dot{f}(\iota(x,\zeta))\chi(\iota(x,\zeta))d\lambda^x(\iota(x,\zeta))\\
    &=\int_{\bb{T}}f(x)\cdot\bar\zeta\cdot\zeta d\lambda_{\bb{T}} = f(x).
\end{align*}

For the second part of the statement, let $c\colon X\to Z$ be a continuous section for $h$. We define a map $\vartheta\colon G\to \Sigma$ by setting
\begin{equation}
\vartheta(\gamma)\coloneqq \overline{c(x)(\sigma)}\cdot \sigma,\quad \gamma\in G_x,\; x\in X,    
\end{equation}
where $\sigma\in\Sigma_x$ is any element with $q(\sigma)=\gamma$. We note that $\vartheta$ is well-defined, since if $\sigma_1,\sigma_2\in\Sigma_x$ are such that $q(\sigma_1)=q(\sigma_2)=\gamma\in G_x$, then there is $\zeta\in\bb{T}$ such that $\zeta \cdot \sigma_1=\sigma_2$. It is clear by definition that $\vartheta$ is a groupoid morphism and we note that $\vartheta$ is continuous: let $(\gamma_i)_{i\in I}\subset G$ be a net with $\gamma_i\to\gamma\in G_x$, where $\gamma_i\in G_{x_i}$ for all $i\in I$. Then $x_i\to x$ and so $c(x_i)\to c(x)$ in $\hat{\Sigma}$, i.e.\ if $\sigma_i\in\Sigma_{x_i}$ and $\sigma\in\Sigma_x$ are such that $\sigma_i\to\sigma$ in $\Sigma$, then $c(x_i)(\sigma_i)\to c(x)(\sigma)$. It thus suffices to show that there exist $\sigma_i\in\Sigma_{x_i}$ and $\sigma\in\Sigma_x$ with $q(\sigma_i)=\gamma_i$, $q(\sigma)=\gamma$ and such that $\sigma_i\to\sigma$ (since then by definition of $\vartheta$ we will have that $\vartheta(\gamma_i)\to\vartheta(\gamma)$). But indeed, the net $(\gamma_i)_{i\in I}$ eventually belongs to a neighborhood $U$ of $\gamma$ on which there is a continuous $S\colon U\to\Sigma$ with $q\circ S=\mathrm{id}_U$, so we can take $\sigma_i=S(\gamma_i)$. Lastly, if $\gamma\in G_x$, and $\sigma\in\Sigma_x$ is such that $q(\sigma)=\gamma$, we have that $q\vartheta(\gamma)=q(\sigma)=\gamma$, so $\vartheta$ is a continuous, homomorphic section for $q$ and thus $\Sigma$ is trivial.
\end{proof}

\begin{lemma}\label{lem:cts-open-surjection-circle}
Let $f\colon \bb{T}\to [0,1]$ be a continuous, open surjection. Then:
\begin{enumerate}[label=\normalfont{(\roman*)}]
    \item\label{it1:circle-to-interval} $|f^{-1}(0)|=|f^{-1}(1)|\eqqcolon n\in\mathbb{N}$ and $|f^{-1}(t)|=2n$ for all $t\in(0,1)$.
    \item\label{it2:circle-to-interval} $\bb{T}\setminus(f^{-1}(0)\sqcup f^{-1}(1))$ is the disjoint union of $2n$ open arcs, each of which has one endpoint in $f^{-1}(0)$ and another in $f^{-1}(1)$. Each arc contains precisely one point of $f^{-1}(t)$ for all $t\in(0,1)$.
    \item\label{it3:circle-to-interval} $f$ admits a continuous section.
\end{enumerate}
\end{lemma}

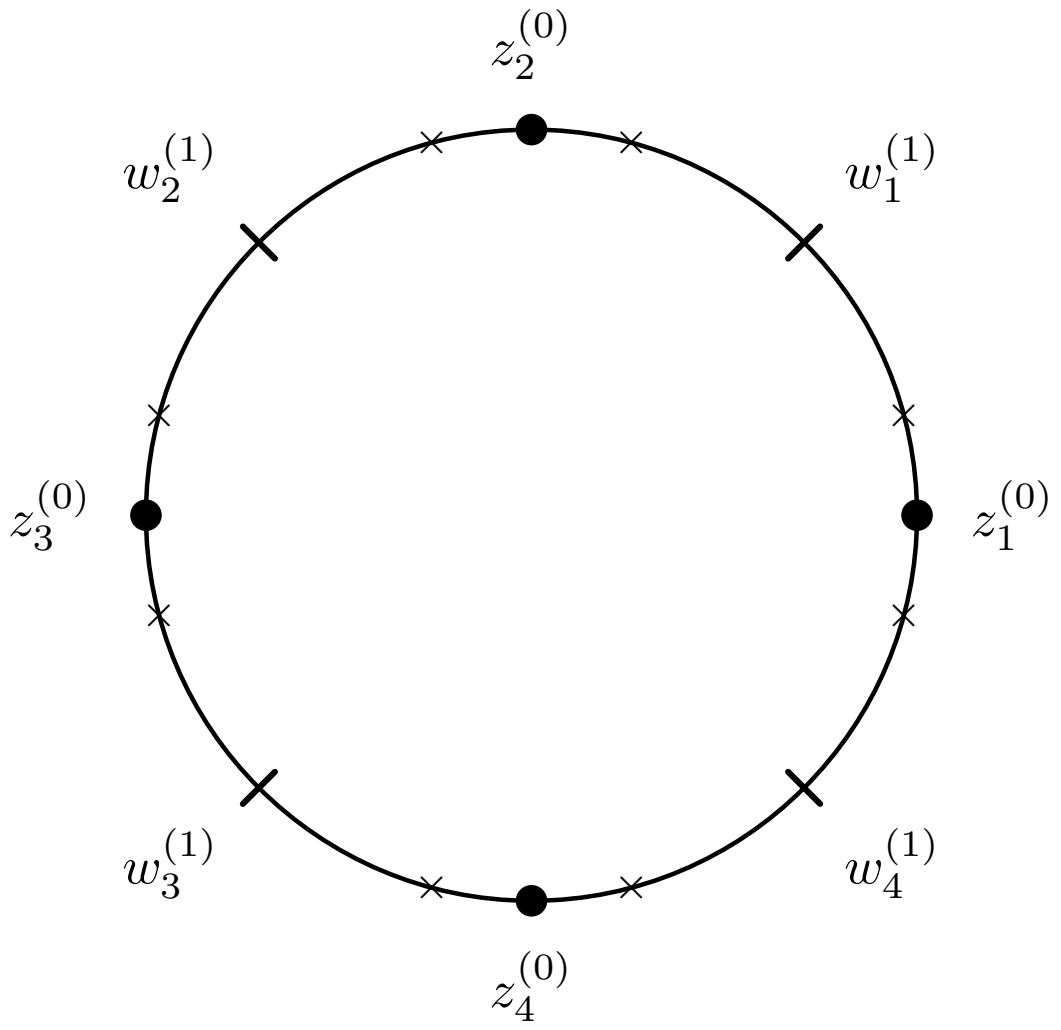
\begin{figure}[ht]
  \centering
\begin{tikzpicture}[
  line cap=round,
  every node/.style={font=\small},
  fibrezero/.style={circle,fill=black,inner sep=2.1pt},
  fibreone/.style={line width=1.15pt}
]
  \def\R{2.55}

  \draw[line width=.85pt] (0,0) circle (\R);

  \foreach \a in {0,90,180,270}
    \node[fibrezero] at (\a:\R) {};

  \foreach \a in {45,135,225,315}{
    \draw[fibreone]
      (\a:{\R-0.15}) -- (\a:{\R+0.15});
  }

  \foreach \a in {15,75,105,165,195,255,285,345}
    \node[inner sep=0pt,font=\scriptsize] at (\a:\R) {$\times$};

  \node[anchor=west]  at ($(0:\R)+(0.22,0)$)       {$z_1^{(0)}$};
  \node[anchor=south] at ($(90:\R)+(0,0.20)$)      {$z_2^{(0)}$};
  \node[anchor=east]  at ($(180:\R)+(-0.22,0)$)    {$z_3^{(0)}$};
  \node[anchor=north] at ($(270:\R)+(0,-0.20)$)    {$z_4^{(0)}$};

  \node[anchor=south west] at ($(45:\R)+(0.13,0.13)$)   {$w_1^{(1)}$};
  \node[anchor=south east] at ($(135:\R)+(-0.13,0.13)$) {$w_2^{(1)}$};
  \node[anchor=north east] at ($(225:\R)+(-0.13,-0.13)$) {$w_3^{(1)}$};
  \node[anchor=north west] at ($(315:\R)+(0.13,-0.13)$) {$w_4^{(1)}$};
\end{tikzpicture}
\caption{The fibres of $f$. The points $\{z_1^{(0)},\dots,z_4^{(0)}\}$ form the set $f^{-1}(0)$ and the points $\{w_1^{(1)},\dots,w_4^{(1)}\}$ form $f^{-1}(1)$.  The points marked with a $\times$ represent the $8$ elements of the set $f^{-1}(t)$ for some $t\in(0,1)$.}
  \label{fig:f-fibres}
\end{figure}

\begin{proof}
Suppose that $f^{-1}(0)$ is infinite. By compactness of $\bb{T}$ and continuity of $f$, there is $z\in\bb{T}$ with $f(z)=0$ such that each open arc around $z$ contains a point $z'\ne z$ with $f(z')=0$. Consider an open arc $\tilde{I}\subset\bb{T}$ around $z$ so that $1\not\in f(\tilde{I})$ and find $z'\ne z$ in $\tilde{I}$ with $f(z')=0$. Let $I\subset\tilde{I}$ be the open arc with endpoints $z$ and $z'$. Then the closure $\bar{I} = I \sqcup \{z,z'\}$ is contained in $\tilde{I}$ and so $f(\bar{I})$ is a closed interval $[0,\alpha]$ with $\alpha<1$. Thus either $f(I)=[0,\alpha]$ or $f(I)=(0,\alpha]$, contradicting that $f$ is open. So, $f^{-1}(0)$ is finite.

Write $f^{-1}(0)=\{z_1^{(0)},\dots,z_n^{(0)}\}$ with $z_i^{(0)}$ being the $i$th point of $f^{-1}(0)$ that is met when moving counter-clockwise on $\bb{T}$ starting from $1\in\bb{T}$. 
For $i=1,\dots,n$ let $J_i$ be the open arc that is drawn when moving counter-clockwise from $z_i^{(0)}$ until another point of $f^{-1}(0)$ is met. The argument of the preceding paragraph shows that each $J_i$ must contain at least one point of $f^{-1}(1)$.  If two points of $f^{-1}(1)$ are contained in some $J_i$, then a symmetric argument as in the preceding paragraph shows that there must exist a point of $f^{-1}(0)$ within $J_i$, which is impossible by construction. This shows that $f^{-1}(1)$ also has cardinality $n$.

Just as for $f^{-1}(0)$, write $f^{-1}(1)=\{w_1^{(1)},\dots, w_n^{(1)}\}$ with $w_i^{(1)}$ being the $i$th point met when moving counter-clockwise on $\bb{T}$ starting from $z_1^{(0)}$. For $i=1,\dots,n$, we let $I_{2i-1}$ (resp.\ $I_{2i}$) be the open arc that is drawn when moving counter-clockwise from $z_i^{(0)}$ to $w_i^{(1)}$ (resp.\ from $w_i^{(1)}$ to $z_{i+1}^{(0)}$, with the convention that $z_{n+1}^{(0)}\coloneqq z_1^{(0)}$). Now each $I_i$ has one endpoint in $f^{-1}(0)$ and another in $f^{-1}(1)$, so by connectedness $f(\overline{I}_i)=[0,1]$. Since $I_i$ does not contain any other point of $f^{-1}(\{0,1\})$, we have that $f(I_i)=(0,1)$, so every $t\in(0,1)$ has a preimage in each $I_i$. The same argument as in the first paragraph of the proof shows that this preimage is unique, and thus establishes \ref{it1:circle-to-interval} and \ref{it2:circle-to-interval}.
Lastly, consider the closed arc $\bar I_1$ in $\bb{T}$. The map $f\vert_{\bar I_1}\colon \bar I_1\to [0,1]$ is a homeomorphism, so let $c\colon[0,1]\to \bb{T}$ be its inverse. Then $c$ is a continuous section for $f$, thus establishing \ref{it3:circle-to-interval}.
\end{proof}

We describe two {\'e}tale, abelian group bundles over $[0,1]$ with dual bundle homeomorphic as a topological space to $\bb{T}$ that will turn out to be the only two possible such bundles (cf.\ \Cref{prop:only-gpm}). For the following examples, let $\mc{I}_0$ be the collection of all intervals $[0,t)$ with $0<t<1$, let $\mc{I}_1$ be the collection of all intervals $(t,1]$ with $0<t<1$ and let $\mc{I}_{(0,1)}$ be the collection of all intervals $(s,t)$ with $0<s<t<1$. We write $\mc{I}_{[0,1)}\coloneqq \mc{I}_0\cup\mc{I}_{(0,1)}$, $\mc{I}_{(0,1]}\coloneqq \mc{I}_{(0,1)}\cup\mc{I}_1$ and $\mc{I}_{[0,1]}\coloneq\mc{I}_0\cup\mc{I}_{(0,1)}\cup\mc{I}_1$. 

\begin{figure}[ht]
  \centering
  \begin{tikzpicture}[
    line cap=round,
    every node/.style={font=\small},
    endpoint/.style={circle,fill=black,inner sep=2.1pt},
    openendpoint/.style={
      circle,draw=black,fill=white,
      line width=.85pt,inner sep=2.1pt
    },
    interval/.style={line width=.85pt},
    tick/.style={line width=1.15pt}
  ]
    \def\t{0.22}

    \begin{scope}
      \def\L{3.8}
      \def\H{0.70}
      \pgfmathsetmacro{\xt}{\t*\L}

      \draw[interval] (0,\H) -- (\L,\H);
      \node[openendpoint] at (0,\H) {};
      \node[openendpoint] at (\L,\H) {};

      \draw[interval] (0,-\H) -- (\L,-\H);
      \node[endpoint] at (0,-\H) {};
      \node[endpoint] at (\L,-\H) {};

      \draw[tick] (\xt,{\H-0.10}) -- (\xt,{\H+0.10});
      \draw[tick] (\xt,{-\H-0.10}) -- (\xt,{-\H+0.10});

      \node[anchor=south] at (\xt,{\H+0.18}) {$\alpha_t$};
      \node[anchor=north] at (\xt,{-\H-0.18}) {$e_t$};
      \node[anchor=north] at (0,{-\H-0.18}) {$e_0$};
      \node[anchor=north] at (\L,{-\H-0.18}) {$e_1$};
    \end{scope}

    \begin{scope}[xshift=7.3cm]
      \def\R{1.85}

      \pgfmathsetmacro{\xc}{(2*\t-1)*\R}
      \pgfmathsetmacro{\yc}{sqrt(\R*\R-\xc*\xc)}

      \draw[interval] (0,0) circle (\R);
      \draw[dashed,line width=.65pt]
        (\xc,-\yc) -- (\xc,\yc);

      \node[endpoint] at (-\R,0) {};
      \node[endpoint] at (\R,0) {};

      \draw[tick] (\xc,{\yc-0.10}) -- (\xc,{\yc+0.10});
      \draw[tick] (\xc,{-\yc-0.10}) -- (\xc,{-\yc+0.10});

      \node[anchor=east] at ({-\R-0.20},0) {$\hat{e}_0$};
      \node[anchor=west] at ({\R+0.20},0)  {$\hat{e}_1$};

      \node[anchor=south] at (\xc,{\yc+0.18})  {$\hat{\alpha}_t$};
      \node[anchor=north] at (\xc,{-\yc-0.18}) {$\hat{e}_t$};
    \end{scope}
  \end{tikzpicture}
  \caption{The bundle $\Gamma_-$ (left) and its dual $\hat{\Gamma}_-$ (right). For $[k]\in\bb{Z}_n$, we denote by $\widehat{[k]}\in\widehat{\bb{Z}_n}$ the character $[\ell]\mapsto e^{2\pi i(k\cdot\ell)/n}$. 
  }
  \label{fig:G-}
\end{figure}
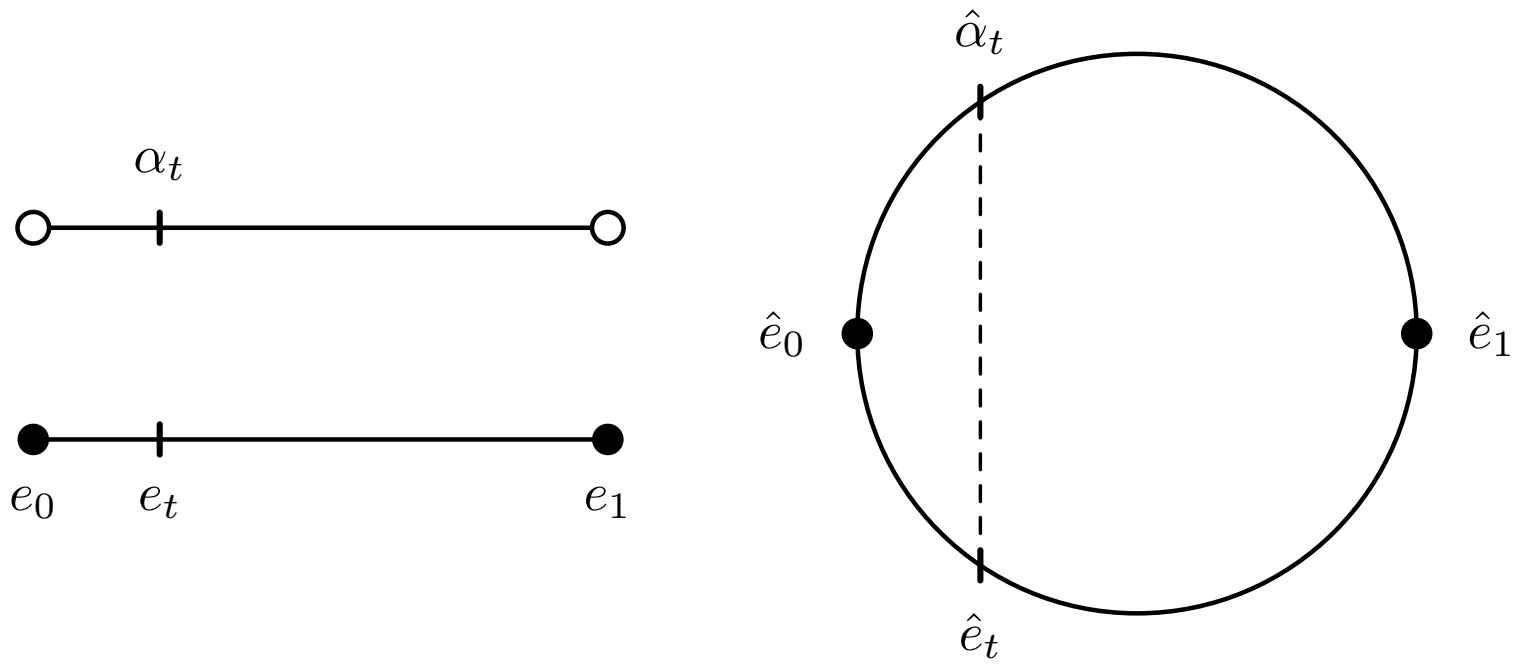

\begin{example}\label{example:Gpm-bundles-minus}{(The bundle $\Gamma_-$; cf.\ \Cref{fig:G-}).} For $t\in(0,1)$, set $\Gamma_t=\bb{Z}_2=\{e_t,\alpha_t\}$, where $e_t$ denotes the neutral element of $\bb{Z}_2$ and $\alpha_t$ is the non-zero element. For $t=0,1$, we let $\Gamma_t$ be the trivial group, which we write as $\{e_t\}$ for notational coherence. Algebraically, the bundle $\Gamma_-$ is defined as the groupoid $\bigsqcup_{t\in[0,1]}\Gamma_t$. The collection 
\begin{equation*}
\big\{\{e_t:t\in U\}: U\in  \mc{I}_{[0,1]}\big\}\cup\big\{\{\alpha_t:t\in U\}: U \in\mc{I}_{(0,1)}\big\}    
\end{equation*}
is a basis for a topology on $\Gamma_-$, which is seen to be a second countable, locally compact, Hausdorff, {\'e}tale groupoid topology. $\Gamma_-$ is thus homeomorphic to the disjoint union $[0,1]\sqcup(0,1)$, with the closed interval representing the unit space. The topology of the dual bundle $\widehat{\Gamma_-}$ as described in Subsection~\ref{subsec:groupoids} ensures that as $t\to0^+$ (resp.\ $t\to 1^-$) the non-trivial characters of $\widehat{\Gamma_t}$ converge to the trivial character in $\widehat{\Gamma_0}$ (resp.\ $\widehat{\Gamma_1}$), and so (a copy of) $[0,1]$ gets glued with (a copy of) $(0,1)$ at the endpoints, producing a circle.
\end{example}

\begin{figure}[ht]
  \centering
  \begin{tikzpicture}[
    line cap=round,
    every node/.style={font=\small},
    endpoint/.style={circle,fill=black,inner sep=2.1pt},
    openendpoint/.style={
      circle,draw=black,fill=white,
      line width=.85pt,inner sep=2.1pt
    },
    interval/.style={line width=.85pt},
    tick/.style={line width=1.15pt}
  ]

    \begin{scope}
      \def\L{3.5}
      \def\xt{0.80}

      \foreach \y in {1.35,0.45,-0.45,-1.35}{
        \draw[interval] (0,\y) -- (\L,\y);
        \draw[tick] (\xt,{\y-0.10}) -- (\xt,{\y+0.10});
      }

      \node[openendpoint] at (0,1.35) {};
      \node[openendpoint] at (\L,1.35) {};

      \node[openendpoint] at (0,0.45) {};
      \node[endpoint] at (\L,0.45) {};

      \node[endpoint] at (0,-0.45) {};
      \node[openendpoint] at (\L,-0.45) {};

      \node[endpoint] at (0,-1.35) {};
      \node[endpoint] at (\L,-1.35) {};
      \node[anchor=north] at (\xt,1.17)  {$\alpha_t+\beta_t$};
      \node[anchor=north] at (\xt,0.27)  {$\beta_t$};
      \node[anchor=north] at (\xt,-0.63) {$\alpha_t$};
      \node[anchor=north] at (\xt,-1.53) {$e_t$};

      \node[anchor=north] at (\L,0.27)  {$\beta_1$};
      \node[anchor=north] at (0,-0.63)  {$\alpha_0$};
      \node[anchor=north] at (0,-1.53)  {$e_0$};
      \node[anchor=north] at (\L,-1.53) {$e_1$};    \end{scope}

    \begin{scope}[xshift=7.3cm]
      \def\R{2.05}
      \def\ang{20}

      \draw[interval] (0,0) circle (\R);
      \draw[dashed,line width=.45pt] (-\R,0) -- (\R,0);
      \draw[dashed,line width=.45pt] (0,-\R) -- (0,\R);
      \foreach \a in {0,90,180,270}
        \node[endpoint] at (\a:\R) {};

      \foreach \a in {
        \ang,
        {180-\ang},
        {180+\ang},
        {360-\ang}
      }{
        \draw[tick]
          (\a:{\R-0.10}) -- (\a:{\R+0.10});
      }

      \node[anchor=east] at ({-\R-0.20},0)
        {$\hat{e}_0$};
      \node[anchor=west] at ({\R+0.20},0)
        {$\hat{\alpha}_0$};
      \node[anchor=south] at (0,{\R+0.20})
        {$\hat{\beta}_1$};
      \node[anchor=north] at (0,{-\R-0.20})
        {$\hat{e}_1$};

      \node[anchor=south west]
        at (\ang:{\R+0.20})
        {$\hat{\alpha}_t\cdot\hat{\beta}_t$};

      \node[anchor=south east]
        at ({180-\ang}:{\R+0.20})
        {$\hat{\beta}_t$};

      \node[anchor=north east]
        at ({180+\ang}:{\R+0.20})
        {$\hat{e}_t$};

      \node[anchor=north west]
        at ({360-\ang}:{\R+0.20})
        {$\hat{\alpha}_t$};
    \end{scope}

  \end{tikzpicture}
  \caption{The bundle $\Gamma_+$ (left) and its dual $\hat{\Gamma}_+$ (right).}
  \label{fig:G+}
\end{figure}
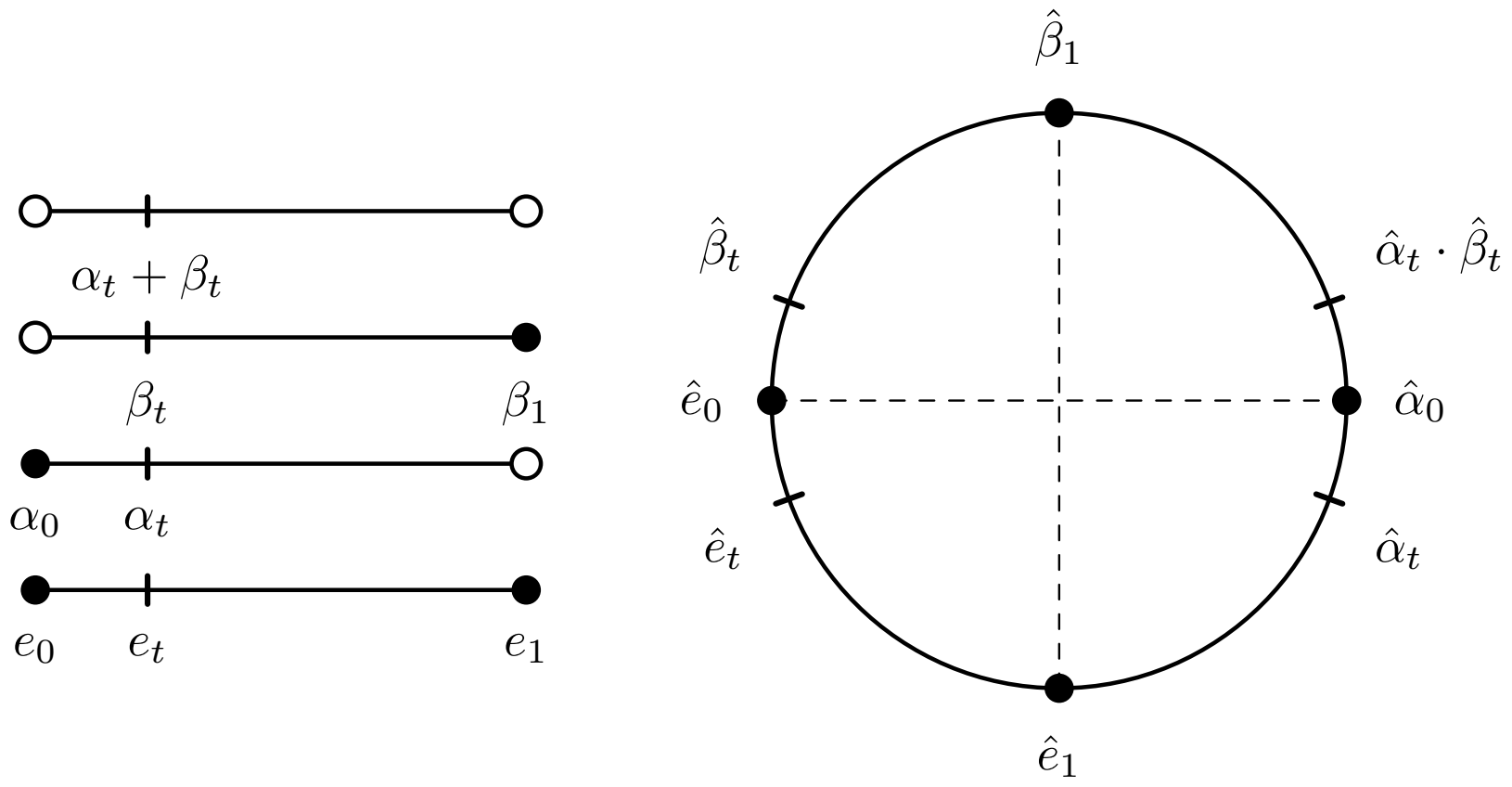

\begin{example}\label{example:Gpm-bundles-plus}{(The bundle $\Gamma_+$; cf.\ \Cref{fig:G+}).}
For $t\in(0,1)$, set $\Gamma_t=\bb{Z}_2\times\bb{Z}_2$, which we write as $\{e_t,\alpha_t,\beta_t,\alpha_t+\beta_t\}$, where $e_t$ denotes the neutral element of $\Gamma_t$ and $\alpha_t,\beta_t$ are commuting elements of order $2$. For $t=0,1$, set $\Gamma_t=\bb{Z}_2$, and we write $\Gamma_0 = \{e_0,\alpha_0\}$ and $\Gamma_1=\{e_1,\beta_1\}$. Algebraically, the bundle $\Gamma_+$ is defined as the groupoid $\bigsqcup_{t\in[0,1]}\Gamma_t$. The collection
\begin{align*}
    &\big\{\{e_t:t\in U\}: U\in \mc{I}_{[0,1]}\big\}\cup\big\{\{\alpha_t:t\in U\}: U\in\mc{I}_{[0,1)}\big\}\cup\\
    &\big\{\{\beta_t:t\in U\}:U\in\mc{I}_{(0,1]}\big\}\cup\big\{\{\alpha_t+\beta_t:t\in U\}: U\in\mc{I}_{(0,1)}\big\}
\end{align*}
is a basis for a topology on $\Gamma_+$ which is seen to be a second countable, locally compact, Hausdorff, {\'e}tale groupoid topology.
Topologically, $\Gamma_+$ is thus homeomorphic to the disjoint union $[0,1]\sqcup(0,1]\sqcup[0,1)\sqcup(0,1)$, with the closed interval representing the unit space. Similarly to $\Gamma_-$, the dual bundle $\hat{\Gamma}_+$ is homeomorphic to a circle.
\end{example}

\begin{proposition}\label{prop:only-gpm}
Let $G$ be a second countable, locally compact, Hausdorff, {\'e}tale, abelian group bundle over the interval $[0,1]$. If $\hat{G}$ is homeomorphic to $\bb{T}$, then $G$ is isomorphic (as a topological groupoid) either to $\Gamma_-$ or to $\Gamma_+$.
\end{proposition}

\begin{proof}
Write $G=\bigsqcup_{t\in[0,1]}G_t$, where each $G_t$ is an abelian group that is discrete with the subspace topology. The restriction of the source map on $\bigsqcup_{t\in(0,1)}G_t$ is a continuous surjection onto $(0,1)$; we claim first that this is a covering map of $(0,1)$, and in fact we will find $n\in\mathbb{N}$ such that for all $t\in(0,1)$ there is an open neighborhood $V\subset(0,1)$ of $t$ such that $\mathsf{s}^{-1}(V)=\bigsqcup_{i=1}^{2n}U_i$ with each $U_i\subset G$ an open set with $\mathsf{s}\vert_{U_i}\colon U_i\to V$ a homeomorphism.

To prove the claim, consider the dual bundle $\hat{G}$ which, by assumption, is homeomorphic to $\bb{T}$. The bundle map $\hat{G}\to [0,1]$ can be seen as a continuous surjection $\bb{T}\to[0,1]$ which is open by \cite[Lemma~1.3]{Renault91} (cf.\ the proof of \Cref{lem:twisted-groupoid-abelian-C*alg})
and note that the preimage of $t\in[0,1]$ under the bundle map $\hat{G}\to[0,1]$ is the Pontryagin dual group $\hat{G}_t$. By \Cref{lem:cts-open-surjection-circle}, we have that $|\hat{G}_0|=|\hat{G}_1|\eqqcolon n\in\bb{N}$ and $|\hat{G}_t|=2n$ for all $t\in(0,1)$. Let $t\in(0,1)$. Since $|G_t|=|\hat{G}_t|$ by Pontryagin duality, we also have that $|G_t|=2n$ and write $G_t=\{g_1,\dots,g_{2n}\}$. Since $G$ is Hausdorff and {\'e}tale, we can find disjoint open bisections $U_1,\dots, U_{2n}\subset G$ such that $g_i\in U_i$ for all $i=1,\dots,2n$. Then $V\coloneqq \bigcap_{i=1}^{2n}\mathsf{s}(U_i)$ is open in $(0,1)$, contains $t$, and we claim that
\begin{equation}
    \mathsf{s}^{-1}(V)=\bigsqcup_{i=1}^{2n} \biggl( U_i\cap \mathsf{s}^{-1}(V) \biggr).
\end{equation}
The non-trivial inclusion follows from a cardinality argument: if $h\in \mathsf{s}^{-1}(V)$, there are $h_i\in U_i$ with $\mathsf{s}(h)=\mathsf{s}(h_i)\eqqcolon \lambda\in[0,1]$ for all $i=1,\dots,2n$. Now $h_1,\dots,h_{2n}$ are pairwise distinct since they belong to pairwise disjoint sets, and so $G_\lambda=\{h_1,\dots,h_{2n}\}$. Since $h\in G_\lambda$, we have that $h=h_i$ for some $i\in\{1,\dots,2n\}$, hence $h\in U_i\cap \mathsf{s}^{-1}(V)$. Also, $s\vert_{U_i\cap \mathsf{s}^{-1}(V)}\colon U_i\cap \mathsf{s}^{-1}(V)\to V$ is clearly a homeomorphism and so the claim is proved.

Since the space $(0,1)$ is simply connected and locally path-connected, \cite[Lemma~2.4.4]{Szamuely09} implies that all of its covering maps are trivial (in the sense of \cite[Example~2.1.2]{Szamuely09}). Thus writing $[2n]$ for the discrete set $\{1,\dots,2n\}$, there is a homeomorphism $h\colon\bigsqcup_{t\in(0,1)}G_t\to (0,1)\times [2n]$ such that 
\begin{equation}\label{eq:pr1-in-h-is-source}
\mathrm{pr}_1\circ h = \mathsf{s}\vert_{\bigsqcup_{t\in(0,1)}G_t},    
\end{equation}
where $\mathrm{pr}_1\colon (0,1)\times [2n]\to(0,1)$ is the first coordinate projection. From this we obtain $G_t\cong G_s$ as groups for all $s,t\in(0,1)$; indeed, given $s,t\in(0,1)$ define $\theta\colon G_t\to G_s$ as follows: since $G_t=\{h^{-1}(t,1),\dots,h^{-1}(t,2n)\}$, we set $\theta(h^{-1}(t,i))\coloneqq h^{-1}(s,i)$ for all $i=1,\dots,2n$. Then $\theta$ is clearly a bijection, and it is moreover a group homomorphism: if $i,j\in[2n]$, then there is some $k=k(i,j,t)\in[2n]$ such that $h^{-1}(t,i)\cdot h^{-1}(t,j)=h^{-1}(t,k)$. It suffices to show that the map $(0,1)\ni t\mapsto k(i,j,t)\in[2n]$ is continuous, since then it will be constant as $(0,1)$ is connected and $[2n]$ is discrete. But this is indeed true, since 
\begin{equation}\label{eq:eq}
k(i,j,t) = \mathrm{pr}_2\circ h (h^{-1}(t,i)\cdot h^{-1}(t,j)),
\end{equation}
and the right-hand-side of \eqref{eq:eq} is a continuous map on $t$.
We have thus shown that there is an abelian group $F$ with cardinality $2n$ and an isomorphism of topological groupoids 
\begin{equation}\label{eq:iso-h}
h\colon\bigsqcup_{t\in(0,1)}G_t\xrightarrow{\cong}(0,1)\times F,
\end{equation}
where the target is the trivial {\'e}tale, abelian bundle over $(0,1)$ with fiber $F$. Dualizing, we obtain a topological groupoid isomorphism $\hat{h}$ from\footnote{Note that the dual bundle topology on the dual of the trivial bundle $(0,1)\times F$ is the product topology on $(0,1)\times \hat{F}$, where $\hat{F}$ denotes the Pontryagin dual of $F$.} $(0,1)\times\hat{F}$ towards the subgroupoid $\bigsqcup_{t\in(0,1)}\hat{G}_t$ of $\hat{G}$. Consider now the maps
\begin{align}
    \vartheta_0\colon \hat{F}\to \hat{G}_0, &\quad \vartheta_1\colon\hat{F}\to \hat{G}_1 \nonumber\\
    \vartheta_0(\chi)\coloneqq\lim_{t\to0^+}\hat{h}(t,\chi),&\quad \vartheta_1(\chi)\coloneqq\lim_{t\to1^-}\hat{h}(t,\chi),\quad \chi\in\hat{F}, \label{lol}
\end{align}
where the limits (the existence of which is shown below) are taken in the topology of $\hat{G}$. Note first that if the limits in \eqref{lol} exist, then they respectively belong to $\hat{G}_0$ and $\hat{G}_1$ due to \eqref{eq:pr1-in-h-is-source}. Let us check that $\vartheta_0,\vartheta_1$ are well-defined. If $\chi\in\hat{F}$ then $\{\hat{h}(t,\chi):t\in(0,1)\}$ is a connected open subset of $\hat{G}$, and thus under the homeomorphism $\hat{G}\cong\bb{T}$ it corresponds to an open arc $I_\chi$. Moreover, $I_\chi$ contains no point identified with a character in $\hat{G}_0\sqcup \hat{G}_1$. By \Cref{lem:cts-open-surjection-circle}~(ii) applied to the composition of the homeomorphism $\bb{T}\cong\hat{G}$ with the bundle map $\hat{G}\to[0,1]$, $I_\chi$ has one endpoint identified with a character $\psi_0\in \hat{G}_0$ and another identified with $\psi_1\in \hat{G}_1$. We claim that $\lim_{t\to0^+}\hat{h}(t,\chi)=\psi_0$ and $\lim_{t\to1^-}\hat{h}(t,\chi)=\psi_1$ and we prove the first claim (the argument for the other is similar). 

Since $G$ is {\'e}tale, given $g\in G_0$ there is an open set $W\subset G$ containing $g$ and $\delta>0$ such that $\mathsf{s}\vert_W\colon W\to[0,\delta)$ is a homeomorphism, with inverse $w\colon[0,\delta)\to W$ (note that $w(0)=g$). The composition $\mathrm{pr}_2\circ h\circ w\vert_{(0,\delta)}\colon(0,\delta)\to F$ is a continuous map with connected domain and discrete codomain, so it is constant; let $a_g\in F$ be such that 
\begin{equation}\label{labelled}
h(w(t))=(t,a_g),\quad t\in(0,\delta).    
\end{equation}
Since $\psi_0$ is a limit point of $\{\hat{h}(t,\chi):t\in(0,1)\}$ there exists a sequence $(t_i)_{i\in \bb{N}}\subset(0,1)$ with $t_i\to0^+$ such that $\hat{h}(t_i,\chi)\to \psi_0$. Since $w(t_i)\to g$ in $G$, we have that $\psi_0(g)=\lim_i \hat{h}(t_i,\chi)(w(t_i))=\chi(a_g)$. To prove the claim it suffices to show that if $g_i\in G_{t'_i}$ are such that $g_i\to g$ in $G$, then $\hat{h}(t'_i,\chi)(g_i)\to\psi_0(g)=\chi(a_g)$. But indeed, eventually $g_i\in W$ and so $g_i=w(t'_i)$ and thus eventually $\hat{h}(t'_i,\chi)(g_i)=\chi(a_g)$.

Since by \Cref{lem:cts-open-surjection-circle} each character in $\hat{G}_0$ and $\hat{G}_1$ is identified with an endpoint of some arc $I_\chi$ for some $\chi \in \hat{F}$, the maps $\vartheta_0$ and $\vartheta_1$ are surjective. Also, $\vartheta_0$ and $\vartheta_1$ are clearly group homomorphisms, since $\hat{h}$ is a groupoid homomorphism. Since $|\hat{F}|=2n$ and $|\hat{G}_0|=|\hat{G}_1|=n$, we have that $|\ker(\vartheta_0)|=|\ker(\vartheta_1)|=2$ and so $\ker(\vartheta_0),\ker(\vartheta_1)$ are both isomorphic to $\bb{Z}_2$. Note that a product $\chi_1^{-1}\chi_2$ lies in $\ker(\vartheta_0)$ (resp.\ $\ker(\vartheta_1)$) precisely when $I_{\chi_1}$ and $I_{\chi_2}$ share the same $\hat{G}_0$-endpoint (resp.\ $\hat{G}_1$-endpoint). It follows that $\hat{F}=\langle\ker(\vartheta_0),\ker(\vartheta_1)\rangle$ since any two successive arcs share a common $\hat{G}_0$-endpoint or a common $\hat{G}_1$-endpoint. We distinguish two cases:

Case 1: $\ker(\vartheta_0)\cap\ker(\vartheta_1)\neq\{1_{\hat{F}}\}$. Since both kernels have cardinality $2$, we then have that $\ker(\vartheta_0)=\ker(\vartheta_1) =\hat{F}$, and thus $\hat{F}\cong\bb{Z}_2$. Consequently, $F\cong\bb{Z}_2$ and $G_0$, $G_1$ are both trivial groups and thus, as subsets of $G$, each of them contains only the respective unit. Since $G^{(0)}=[0,1]$ (as topological spaces) by assumption and $G^{(0)}$ is both closed and open in $G$ (since $G$ is Hausdorff and {\'e}tale), together with the isomorphism of \eqref{eq:iso-h} this shows that $G\cong \Gamma_-$ as topological groupoids.

Case 2: $\ker(\vartheta_0)\cap\ker(\vartheta_1)=\{1_{\hat{F}}\}$. Then $\hat{F}\cong \bb{Z}_2\times\bb{Z}_2$, whence $F\cong\bb{Z}_2\times\bb{Z}_2$ and $G_0\cong G_1\cong\bb{Z}_2$ and so $G$ is algebraically isomorphic to $\Gamma_+$. By the isomorphism \eqref{eq:iso-h}, the fact that $G^{(0)}=[0,1]$ by assumption and that $G^{(0)}$ is both closed and open in $G$, it suffices to describe the open neighborhoods of the non-identity elements $g_0\in G_0$ and $g_1\in G_1$. Arguing as we did around \eqref{labelled}, we obtain $\delta_0,\delta_1>0$, open sets $g_0\in W_0\subset G$ and $g_1\in W_1\subset G$, continuous sections $w_0\colon[0,\delta_0)\to W_0$ and $w_1\colon (1-\delta_1,1]\to W_1$ for the source map, with $w_0(0)=g_0$ and $w_1(1)=g_1$, and group elements $\alpha,\beta\in F$ such that $w_0(t)=h^{-1}(t,\alpha)$ for all $t\in(0,\delta_0)$ and $w_1(t)=h^{-1}(t,\beta)$ for all $t\in(1-\delta_1,1)$. Then $\vartheta_0(\chi)(g_0)=\chi(\alpha)$ and $\vartheta_1(\chi)(g_1)=\chi(\beta)$ for all $\chi\in \hat{F}$. Since $\ker(\vartheta_0)\cap\ker(\vartheta_1)=\{1_{\hat{F}}\}$ and $g_0,g_1$ are the only non-trivial elements in $G_0$ and $G_1$ respectively, it follows that $\alpha\neq \beta$. Together with \eqref{eq:iso-h}, this shows that $G\cong\Gamma_+$ as topological groupoids.
\end{proof}

The following statement and its elementary proof were obtained with ChatGPT 6 Astra. After initially avoiding giving a reference, it eventually pointed us to a lemma attributed to R.\ Godement, namely \cite[Lemma~1.1]{MargalefRoigOutereloDominguez94}, which is almost the same as the statement below.

\begin{lemma}\label{lemma:robot's-input}
Let $E,X$ be metrizable spaces, let $p\colon E\to X$ be a local homeomorphism and let $L\subset X$ be a nonempty subset. Suppose there is a continuous section $c\colon L\to E$ for $p$. Then, there is an open neighborhood $L\subset V\subset X$ and a continuous section $\tilde{c}\colon V\to E$ for $p$ that extends $c$.
\end{lemma}

\begin{proof}
Let $d_{E,0},d_X$ be compatible metrics for the topologies of $E$ and $X$ respectively. We replace the metric $d_{E,0}$ with
\begin{equation}
    d_E(e_1,e_2)\coloneqq d_{E,0}(e_1,e_2)+d_X(p(e_1),p(e_2)),\quad e_1,e_2\in E
\end{equation}
which is a metric that is equivalent to $d_{E,0}$ since $p$ is continuous. Note that $p\colon(E,d_E)\to(X,d_X)$ is contractive, i.e.\ $d_X(p(e_1),p(e_2))\leq d_E(e_1,e_2)$ for all $e_1,e_2\in E$. Set $\rho(e)\coloneqq d_E(e,c(L))$ and consider
\[
B\coloneqq \{e\in E: \exists \; e'\in E\text{ with } e\ne e',\; p(e)=p(e') \text{ and }\rho(e')\le \rho(e)\}.
\]
Then $p\vert_{E\setminus B}$ is injective: if $e_1,e_2\in E\setminus B$ with $e_1 \neq e_2$ are such that $p(e_1)=p(e_2)$, then either $\rho(e_1)\le\rho(e_2)$ (thus $e_2\in B$) or $\rho(e_2)\le\rho(e_1)$ (thus $e_1\in B$). 

We claim that $\overline{B}\cap c(L)=\emptyset$. Indeed, if this was not the case then let $(e_n)_{n\in\bb{N}}\subset B$ be a sequence that converges to $c(x)$ for some $x\in L$ (in particular $\rho(e_n)\to0$). Find $(e'_n)_{n\in\bb{N}}\subset E$ such that $e'_n\ne e_n$, $p(e_n)=p(e'_n)$ and $\rho(e'_n)\le\rho(e_n)$ for all $n\in\bb{N}$ (in particular $\rho(e'_n)\to0$). For each $n\in\bb{N}$, choose $x_n\in L$ such that $d_E(e'_n,c(x_n))\to0$. Note that
\begin{align*}
    d_X(x_n,p(e_n))&=d_X(pc(x_n),p(e_n))\\
    &= d_X(pc(x_n),p(e'_n))\\
    &\le d_E(c(x_n),e'_n)\to0. 
\end{align*}
In particular, since $e_n\to c(x)$ we have that $p(e_n)\to pc(x)=x$, and thus $x_n\to x$ as well due to the preceding calculation. Since $c$ is continuous on $L$, $c(x_n)\to c(x)$, and thus $e'_n\to c(x)$ as well. Since $p$ is a local homeomorphism, there is a neighborhood of $c(x)$ on which $p$ is injective. Since for large $n$ we have that both $e_n$ and $e'_n$ lie in that neighborhood and since $p(e_n)=p(e'_n)$ by assumption, we conclude that $e_n=e'_n$, a contradiction.

Thus $V\coloneqq p(E\setminus \overline{B})$ is an open set that contains $L$ and $p\vert_{E\setminus \overline{B}}\colon E\setminus\overline{B}\to V$ is a homeomorphism onto $V$. Its inverse is a continuous section $\tilde{c}\colon V\to E$ for $p$ and extends $c$, since for $x\in L$ we have that $c(x)=\tilde{c}pc(x)=\tilde{c}(x)$.
\end{proof}

\begin{proposition}\label{prop:gluings-gpm-on-pair-alltwiststrivial}
Let $G$ be a second countable, locally compact, Hausdorff, {\'e}tale groupoid with compact unit space, such that $G$ contains the pair groupoid $\bb{N}\times\bb{N}$ as a dense, open subgroupoid whose complement is isomorphic (as a topological groupoid) either to $\Gamma_-$ or $\Gamma_+$. If $\Sigma$ is a locally compact, Hausdorff twist on $G$ such that $\Sigma\vert_{G\setminus (\bb{N}\times\bb{N})}$ is trivial as a twist on $G\setminus (\bb{N}\times\bb{N})$, then $\Sigma$ is trivial. 
\end{proposition}
\begin{proof}
Put $X=G^{(0)}$, $H=G \setminus (\bb{N} \times \bb{N})$ and identify $X \setminus \bb{N}$ with $[0,1]$.
First note that in both cases $G$ has covering dimension $1$. Indeed, by Urysohn's metrization theorem, $G$ is metrizable, and $G$ is the union of the closed one-dimensional subspace $H$ and the open zero-dimensional subspace $\bb{N} \times \bb{N}$. 
By \cite[Corollary~1.5.5]{Engelking78}, $G$ has covering dimension 1.
Let $\Sigma$ be a locally compact, Hausdorff twist on $G$. By \Cref{prop:one-dimensional-all-twists-cocycles}, $\Sigma$ is induced by some $\sigma\in Z^2_{\mathrm{cts}}(G,\bb{T})$, so we aim to find a continuous $b_G\colon G \to \bb{T}$ such that $\sigma = \partial b_G$.

By assumption, there is a continuous $b_H\colon H\to\bb{T}$ such that $\sigma\vert_{H^{(2)}}=\partial b_H$ and $b_H=1$ on $H^{(0)}$. Since $H$ is the disjoint union of intervals (cf.\ \Cref{example:Gpm-bundles-minus,example:Gpm-bundles-plus}), there is a continuous map $\ell_H\colon H\to\bb{R}$, with $\ell_H=0$ on $H^{(0)}$, such that $b_H=e^{2\pi i\ell_H}$ (cf.\ \cite[Proposition~1.33]{Hatcher02}). By first extending $\ell_H$ as $\ell_H=0$ on $X$, then using that $H\cup X$ is closed in $G$ and applying Tietze's extension theorem, we obtain a continuous $\ell_G \colon G\to\bb{R}$ extending $\ell_H$. Therefore, $d\coloneqq e^{2\pi i\ell_G}\colon G\to \bb{T}$ is continuous and satisfies $d\vert_H=b_H$ and $d\vert_X=1$.
Since $[\sigma]=[\sigma\cdot (\partial d)^{-1}]$ in $H^2_\mathrm{cts}(G,\bb{T})$, we can assume without loss of generality that
\begin{equation}\label{eq:gpm-boundary-cocycle-one}
    \sigma\vert_{H^{(2)}}=1.
\end{equation}
In particular, we can assume that $b_H$ is the constant map $1$.

Clearly $H^2_{\mathrm{cts}}(\bb{N} \times \bb{N}, \bb{T})=0$, and thus there exists a normalized map $b_{\bb{N} \times \bb{N}} \colon \bb{N} \times \bb{N} \to \bb{T}$ such that $\sigma\vert_{(\bb{N}\times\bb{N})^{(2)}} = \partial b_{\bb{N} \times \bb{N}}$.
While the map $b\coloneqq b_{\bb{N} \times\bb{N}}\sqcup 1_H\colon G\to\bb{T}$ does satisfy $\partial b =\sigma$, it is not necessarily continuous on $H$ and thus we cannot conclude that $[\sigma]=0_{H^2_{\mathrm{cts}}(G,\bb{T})}$. 
We shall modify $b_{\bb{N}\times\bb{N}}$ in the following way: for a map $a\colon\bb{N}\to\bb{T}$, define $b_{\bb{N} \times\bb{N}}^{(a)}\colon\bb{N}\times\bb{N}\to\bb{T}$ by 
\begin{equation}\label{eq:modified-coboundary}
    b_{\bb{N}\times\bb{N}}^{(a)}(m,n)
    \coloneqq
    b_{\bb{N}\times\bb{N}}(m,n)\cdot\frac{a(m)}{a(n)},
    \qquad (m,n)\in\bb{N}\times\bb{N},
\end{equation}
and note that $\partial b_{\bb{N}\times\bb{N}}^{(a)}=\partial b_{\bb{N}\times\bb{N}}=\sigma\vert_{(\bb{N}\times\bb{N})^{(2)}}$. In particular, if $b_G^{(a)}\colon G\to \bb{T}$ is the map $b_G^{(a)}\coloneqq b_{\bb{N}\times\bb{N}}^{(a)}\sqcup b_H$, then $\partial b_G^{(a)}=\sigma$, so we aim to find an appropriate $a\colon\bb{N}\to\bb{T}$ so that $b_G^{(a)}$ is also continuous at all points of $H$. 
Let us remark that for any $a\colon \bb{N} \to \bb{T}$, we have
\begin{equation}\label{eq:gpm-primitive-identities}
    b_G^{(a)}(\gamma\eta)
    =\frac{b_G^{(a)}(\gamma)\cdot b_G^{(a)}(\eta)}
            {\sigma(\gamma,\eta)} \quad \text{ and } \quad
    b_G^{(a)}(\gamma^{-1})
    =\frac{\sigma(\gamma^{-1},\gamma)}
            {b_G^{(a)}(\gamma)}.
\end{equation}
We now distinguish cases.

Case 1: $H\cong\Gamma_-$. Let $A=\{\alpha_t:t\in(0,1)\}$. 
We apply Lemma \ref{lemma:robot's-input} for the source map $\mathsf{s}\colon G\to X$ and the range map $\mathsf{r}\colon G\to X$. The map $c\colon(0,1)\to G$ given by $c(t)=\alpha_t$ is a continuous section both for $\mathsf{s}$ and $\mathsf{r}$, and so there are open sets $V_\mathsf{s},V_\mathsf{r}\subset X$ with $(0,1)\subset V_\mathsf{s}\cap V_\mathsf{r}$, and continuous maps $\tilde{c}_\mathsf{s}\colon V_\mathsf{s}\to G$ and $\tilde{c}_\mathsf{r}\colon V_\mathsf{r}\to G$ that both extend $c$ and are sections for $\mathsf{s}$ and $\mathsf{r}$ respectively. 
Then $U_0\coloneqq \tilde{c}_\mathsf{s}(V_\mathsf{s})\cap\tilde{c}_\mathsf{r}(V_\mathsf{r})\subset G$ is an open (because $\mathsf{r},\mathsf{s}$ are local homeomorphisms) bisection containing $A$. Hence, $U\coloneqq(U_0\cap U_0^{-1})\setminus X$ is a self-inverse (i.e.\ $U=U^{-1}$) open bisection containing $A$ and no units.

Let $D=\mathsf{s}(U)\cap\bb{N}$. Then there is a free involution $\varphi\colon D\to D$ such that $U\cap(\bb{N}\times\bb{N}) =\{(\varphi(n),n):n\in D\}$. Write $D=E\sqcup \varphi(E)$ for some $E\subset D$ (this is possible since $\bb{N}$ is well-ordered) and set $a(n) = 1$ for $n\in E$ and
\begin{equation}
    a(\varphi(n)) \coloneqq b_{\bb{N}\times\bb{N}}(\varphi(n),n)^{-1},\quad n\in E.
\end{equation}
Then $b_G^{(a)}(\varphi(n),n)=1$ for all $n\in E$ and by
\eqref{eq:gpm-primitive-identities},
\begin{equation*}
    b_G^{(a)}(n,\varphi(n))
    =\sigma((n,\varphi(n)),(\varphi(n),n)), \quad n \in E.
\end{equation*}
Also set $a(n)=1$ for $n\in \bb{N} \setminus D$. It now suffices to check continuity of $b_G^{(a)}$ at $A$, since $G^{(0)}$ is open in $G$ and $b_G^{(a)}=1$ on $G^{(0)}$.
Let $(\gamma_j)_{j\in \bb{N}} \subset \bb{N}\times \bb{N}$ be such that $\gamma_j\to\alpha_t$ for some $t \in (0,1)$. Eventually, $\gamma_j$  lies in $U$ so without loss of generality assume that $\gamma_j = (\varphi(m_j),m_j)$ for some $m_j \in D$; if $m_j\in E$, then $b_G^{(a)}(\gamma_j)=1$, and if $m_j\in \varphi(E)$, then $b_G^{(a)}(\gamma_j)=\sigma(\gamma_j,\gamma_j^{-1})$. By continuity of $\sigma$ and since $\alpha_t^{-1} = \alpha_t$ and using \eqref{eq:gpm-boundary-cocycle-one}, we obtain $b_G^{(a)}(\gamma_j) \to 1 = b_G^{(a)}(\alpha_t)$. This proves the statement for $\Gamma_-.$

Case 2: $H\cong\Gamma_+$. Let $A_0=\{\alpha_t:0\leq t<1\}$, $A_1=\{\beta_t:0<t\leq1\}$, and $A_2=\{\alpha_t+\beta_t:0<t<1\}$. Since $A_0$, $A_1$ are disjoint closed sets, using normality and applying \Cref{lemma:robot's-input} as before, we obtain two disjoint open bisections respectively containing $A_0$ and $A_1$; removing the unit space and $A_2$ from each and intersecting each with its inverse, we obtain disjoint self-inverse open bisections $V_0$ and $V_1$, containing no units and satisfying $V_0\cap H=A_0$ and $V_1\cap H=A_1$. Note that $V_0V_1\cap V_1V_0$ is an open bisection containing $A_2$, disjoint from $V_0$ and $V_1$ since these contain no units, and set $W\coloneqq \mathsf{s}(V_1V_0\cap V_0V_1)\subset X$, which is thus an open set containing $(0,1)$.

Let $\varphi_0\colon \mathsf{s}(V_0) \to \mathsf{r}(V_0)=\mathsf{s}(V_0)$ and $\varphi_1\colon \mathsf{s}(V_1) \to \mathsf{r}(V_1)=\mathsf{s}(V_1)$ denote the partial involutions of $X$ induced by the self-inverse bisections $V_0$ and $V_1$ respectively, and note that 
\begin{equation}\label{eq:ext-id}
    \varphi_0\vert_{[0,1)}=\mathrm{id}_{[0,1)} \quad \text{and} \quad \varphi_1\vert_{(0,1]}=\mathrm{id}_{(0,1]}.
\end{equation}
 If $n\in\bb{N}\cap W$, then both compositions $\varphi_0\varphi_1(n)$, $\varphi_1\varphi_0(n)$ are defined and must be equal. Moreover,
\begin{equation}
\varphi_0(\bb{N}\cap W)=\varphi_1(\bb{N}\cap W)=\varphi_0\varphi_1(\bb{N}\cap W)=\varphi_1\varphi_0(\bb{N}\cap W)=\bb{N}\cap W.    
\end{equation}

Also choose an open neighborhood $\Omega_0$ of $0\in[0,1]$ in $X$ such that $\Omega_1\coloneqq\operatorname{int}(X\setminus\Omega_0)$ contains $1\in[0,1]$.
Define $U_i\subset V_i$ as
\begin{equation*}
  U_i \coloneqq A_i \cup (V_i\cap \mathsf{s}^{-1}(\Omega_i)\cap\mathsf{r}^{-1}(\Omega_i))\cup(V_i\cap \mathsf{s}^{-1}(\bb{N}\cap W)), \quad i=0,1.
\end{equation*}
$U_0$ and $U_1$ are self-inverse bisections, and moreover they are open: for $U_0$ it suffices to show that $U_0$ contains a neighborhood of each $\alpha_t$, $0\le t<1$. Note that $V_0\cap \mathsf{s}^{-1}(W)\subset A_0\cup (V_0\cap \mathsf{s}^{-1}(\bb{N}\cap W))\subset U_0$ and that $V_0\cap \mathsf{s}^{-1}(W)$ is open and contains all $\alpha_t$ for $t\in(0,1)$. Also $V_0\cap \mathsf{s}^{-1}(\Omega_0)\cap \mathsf{r}^{-1}(\Omega_0)\subset U_0$ is a neighborhood of $\alpha_0$. Analogously, $U_1$ is also open.

Let $D_i\coloneqq \mathsf{s}(U_i)\cap\bb{N}$, $i=0,1$. Then $U_i\cap(\bb{N}\times\bb{N}) =\{(\varphi_i(n),n):n\in D_i\}$, $\varphi_i(D_i)=D_i$, and for $(n_j)_{j\in\bb{N}}\subset D_i$ we have that
\begin{equation}\label{eq:gpm-involutions-boundary-limits}
    n_j\to t
    \quad\Longrightarrow\quad
    \varphi_i(n_j)\to t, \quad t\in[0,1].
\end{equation}
This is obvious if $i=0$ and $t\in[0,1)$ or if $i=1$ and $t\in(0,1]$ by \eqref{eq:ext-id}. For $i=0$ and $t=1$, or for $i=1$ and $t=0$, this follows by compactness of $X$. 

Note that $D_0\cap D_1=W\cap\bb{N}$. As in the previous case, we find subsets $E\subset D_0\cap D_1$, $E_0\subset D_0\setminus D_1$ and $E_1\subset D_1\setminus D_0$ such that
\begin{align}
        D_0\cap D_1 &= E\sqcup \varphi_0(E)\sqcup \varphi_1(E)\sqcup \varphi_0\varphi_1(E),\label{llol}\\
        D_0\setminus D_1&=E_0\sqcup \varphi_0(E_0),\\
        D_1\setminus D_0&=E_1\sqcup \varphi_1(E_1),
\end{align}
where for disjointness in \eqref{llol} we used that $U_i\subset V_i$ and that $V_0,V_1,V_0V_1\cap V_1V_0$ are disjoint. Set $a(n)\coloneqq 1$ for $n\in  E\sqcup E_0\sqcup E_1\sqcup (\bb{N}\setminus(D_0\cup D_1))$ and
\begin{equation}\label{eq:easylife}
    a(\varphi_i(n))\coloneqq b_{\bb{N}\times\bb{N}}(\varphi_i(n),n)^{-1},\quad n\in E\sqcup E_i,\; i=0,1.
\end{equation}
It remains to define $a$ on the set $\varphi_0\varphi_1(E)=\varphi_1\varphi_0(E)$; for this we use $\Omega_i$, which will ensure continuity of $b_G^{(a)}$ at $\alpha_0$ and $\beta_1$. We set
\begin{equation}\label{eq:hardlife}
    a(\varphi_0\varphi_1(n)) \coloneqq\begin{cases} b_{\bb{N}\times\bb{N}}(\varphi_0\varphi_1(n), \varphi_1(n))^{-1}\cdot a(\varphi_1(n)),&\quad n\in E\cap \Omega_0\\ b_{\bb{N}\times\bb{N}}(\varphi_0\varphi_1(n),\varphi_0(n))^{-1}\cdot a(\varphi_0(n)), &\quad n\in E\cap(X\setminus \Omega_0). \end{cases}
\end{equation}

We check that $b_G^{(a)}$ is continuous on $H$. Let  $(\gamma_j)_{j \in \bb{N}} \subset \bb{N} \times \bb{N}$ be such that $\gamma_j\to \alpha_t$ for some $t\in(0,1)$. Eventually $\gamma_j\in U_0$ and write $\gamma_j=(\varphi_0(m_j),m_j)$. Since $m_j\to t$, eventually $m_j\in W \cap\bb{N} = D_0\cap D_1$; we assume without loss of generality that this holds for all $j\in\bb{N}$. By \eqref{eq:gpm-involutions-boundary-limits}, we observe that $\varphi_0(m_j) \to t$, $\varphi_1(m_j) \to t$, and $\varphi_0(\varphi_1(m_j)) \to t$. Consider the auxiliary $\eta_j \coloneqq (\varphi_1\varphi_0(m_j),\varphi_1(m_j))$, $\delta_j\coloneqq (m_j,\varphi_1(m_j))$, and $\kappa_j\coloneqq  (\varphi_0(m_j),\varphi_0\varphi_1(m_j))$ for which we have that $\delta_j\to \beta_t$, $\kappa_j\to\beta_t$, and $\eta_j\to \alpha_t$ by our observation, the fact that $(\eta_j)_{j\in\bb{N}}\subset U_0$ and $(\delta_j)_{j\in\bb{N}},(\kappa_j)_{j\in\bb{N}}\subset U_1$, and $U_0,U_1$ being bisections. There are four cases for a $\gamma_j=(\varphi_0(m_j),m_j)$:
\begin{enumerate}[label=(\roman*)]
    \item\label{case1} either $m_j\in E$ and thus $b_G^{(a)}(\gamma_j)=1$ directly by \eqref{eq:easylife},
    \item\label{case2} either $m_j\in \varphi_0(E)$ and thus $b_G^{(a)}(\gamma_j)=\sigma(\gamma_j,\gamma_j^{-1})$ by \eqref{eq:gpm-primitive-identities},
    \item either $m_j\in\varphi_1(E)$ and here we distinguish two subcases:
    \begin{enumerate}
        \item\label{case31}  if $\varphi_1(m_j)\in E\cap \Omega_0$, then $b_G^{(a)}(\gamma_j)  = 1$ by the first case of \eqref{eq:hardlife};
        \item\label{case32} if $\varphi_1(m_j)\in E\cap (X\setminus\Omega_0)$, then using the second case of \eqref{eq:hardlife}, \eqref{eq:easylife}, the fact that $\kappa_j\eta_j=\gamma_j\delta_j$, and that $\sigma\vert_{(\bb{N}\times\bb{N})^{(2)}}=\partial b_{\bb{N}\times\bb{N}}$ we have that $b_G^{(a)}(\gamma_j)=\sigma(\gamma_j,\delta_j)\cdot\sigma(\kappa_j,\eta_j)^{-1}$,
    \end{enumerate}
    \item\label{case4} or $m_j\in\varphi_0\varphi_1(E)$ and again we distinguish two subcases:
    \begin{enumerate}
    \item\label{case41} if $\varphi_0\varphi_1(m_j)\in E\cap \Omega_0$, then by \eqref{eq:easylife} and the first case of \eqref{eq:hardlife} we have $b_G^{(a)}(\gamma_j)=\sigma(\gamma_j,\gamma_j^{-1})$;
    \item\label{case42} if $\varphi_0\varphi_1(m_j)\in E\cap(X\setminus \Omega_0)$, then using that $\kappa_j\eta_j=\gamma_j\delta_j$, that $\sigma\vert_{(\bb{N}\times\bb{N})^{(2)}}=\partial b_{\bb{N}\times\bb{N}}$, the second case of \eqref{eq:hardlife}, \eqref{eq:easylife} and \eqref{eq:gpm-primitive-identities}, we have $b_G^{(a)}(\gamma_j)=\sigma(\gamma_j,\delta_j)\cdot \sigma(\eta_j^{-1},\eta_j)\cdot \sigma(\kappa_j,\eta_j)^{-1}$.
    \end{enumerate}
\end{enumerate}
Thus, by \eqref{eq:gpm-boundary-cocycle-one} and continuity of $\sigma$, as $j\to\infty$, $b_G^{(a)}(\gamma_j)$ approaches $1$. An analogous argument shows that $b_G^{(a)}$ is continuous at $\beta_t$ for $t\in(0,1)$.

Next, suppose that $(\gamma_j)_{j \in \bb{N}} \subset \bb{N} \times \bb{N}$ converges to $\alpha_0$. Eventually $\gamma_j\in U_0$ and so $\gamma_j = (\varphi_0(m_j),m_j)$ for $m_j \in D_0$.
By \eqref{eq:gpm-involutions-boundary-limits}, eventually 
\begin{equation*}
m_j\in (D_0\setminus D_1)\cup\{m\in D_0\cap D_1: \{m,\varphi_0(m),\varphi_1(m),\varphi_0\varphi_1(m)\}\subset\Omega_0\}.    
\end{equation*}
If $m_j\in D_0\setminus D_1=E_0\sqcup \varphi_0(E_0)$, then either $b_G^{(a)}(\gamma_j)=1$ or $b_G^{(a)}(\gamma_j)=\sigma(\gamma_j,\gamma_j^{-1})$ (just as for cases \ref{case1}, \ref{case2} above). If $m_j\in D_0\cap D_1$ and $m_j$, $\varphi_0(m_j)$, $\varphi_1(m_j)$, $\varphi_0\varphi_1(m_j)\in\Omega_0$, then the same case distinction as above shows that $b_G^{(a)}(\gamma_j)$ is either $1$ or $\sigma(\gamma_j,\gamma_j^{-1})$ (in particular, cases \ref{case32} and \ref{case42}, which would cause an issue as for $t=0$ the sequences $(\delta_j)_{j\in\bb{N}}$,$(\kappa_j)_{j\in\bb{N}}$ do not converge since there is no element $\beta_0$, do not occur). Thus $\lim_{j\to\infty}b_G^{(a)}(\gamma_j)=1$ as desired. An analogous argument shows that $b_G^{(a)}$ is continuous at $\beta_1$.

Finally, note that $U_0 U_1$ is an open bisection containing $A_2$. Thus a sequence $(\gamma_j)_{j \in \bb{N}} \subset \bb{N} \times \bb{N}$ converging to $\alpha_t+\beta_t$ for some $t \in (0,1)$ eventually factors as $\gamma_j = \lambda_j\mu_j$, where $\lambda_j\to\alpha_t$ and $\mu_j\to\beta_t$ (cf.\ \eqref{eq:gpm-involutions-boundary-limits}), and by \eqref{eq:gpm-primitive-identities}
\begin{equation*}
    b_G^{(a)}(\lambda_j\mu_j)
    =\frac{b_G^{(a)}(\lambda_j)\cdot b_G^{(a)}(\mu_j)}
            {\sigma(\lambda_j,\mu_j)}
    \longrightarrow1.
\end{equation*}
This shows that $b_G^{(a)}$ is continuous also on $A_2$ and completes the proof.
\end{proof}

\section{Spectrum rigidity of Cartan subalgebras in non-trivial extensions}\label{sec:spec-rigidity}

\noindent In this section we describe the spectra of Cartan subalgebras in unital, essential extensions of $C(\bb{T})$ by $\mc{K}$.

\begin{lemma}\label{lem:all-masas-in-compacts-are-conjugate}
If $\mc{H}$ is a Hilbert space, then all masas in $\kh$ are $\mathrm{C}^\ast$-diagonals and conjugate to each other.
\end{lemma}

\begin{proof}
Every orthonormal basis $E$ of $\mc{H}$ defines a $\mathrm{C}^\ast$-diagonal $D_E\subset\kh$ that consists of the compact diagonal operators with respect to $E$.
Any two such masas are conjugate by considering the (inner) automorphism induced by the unitary in $\bh$ that maps one orthonormal basis onto the other, so it suffices to show that any masa $ D\subset \kh$ is of that form. 
As $D$ is abelian, all elements in $D$ are commuting compact normal operators. By the spectral theorem \cite[Theorems~7.6 and 7.5]{Conway90}, these are simultaneously diagonalizable, i.e.\ there is an orthonormal basis $E$ of $\mc{H}$ consisting of eigenvectors for all elements of $D$. It follows that $D\subset D_E$ and by maximality $D=D_E$.
\end{proof}

\begin{definition}\label{def:transpose}    
For an orthonormal basis $\{e_i\}_{i\in I}$ of a Hilbert space $\mc{H}$, let $J\colon\mc{H}\to\mc{H}$ be the conjugate linear isometry satisfying $J(\lambda e_i) = \bar\lambda e_i$ for all $\lambda\in\bb{C}$ and all $i\in I$. For $T\in\mc{B}(\mc{H})$, we define the \emph{transpose} of $T$ with respect to $\{e_i\}_{i\in I}$ as the linear operator $T^\mathrm{tr} \coloneqq JT^*J\in\mc{B}(\mc{H})$. 
\end{definition}

\begin{remark}\label{rmk:anti-star-hom-index}
The map $T\mapsto T^\mathrm{tr}$ is an anti-$^*$-isomorphism of $\mc{B}(\mc{H})$ and is its own inverse, since $J^2=\mathrm{id}_\mc{H}$. Note that for $v\in\bh$ a partial isometry, $v^\mathrm{tr}$ is also a partial isometry, and $\dim(\ker(v^{\mathrm{tr}}))=\dim(\ker(v^*))$. In particular, if $v$ is in addition Fredholm, then $v^\mathrm{tr}$ is also Fredholm and $\mathrm{ind}_\Phi(v^\mathrm{tr})=-\mathrm{ind}_\Phi(v)$. 
\end{remark}

\begin{proposition}\label{prop:anti-iso}
    Let $0\to \mc{K}\to E\xrightarrow{\pi_E}C(\bb{T})\to0$ be a unital, essential extension. Assume there is an anti-$^*$-isomorphism $\alpha\colon E\to E$ such that $\alpha(\mc{K})=\mc{K}$ and such that the induced isomorphism on $C(\bb{T})$ is the identity map (i.e.\ $\pi_E\circ\alpha = \pi_E$). Then the extension is trivial.
\end{proposition}

\begin{proof}
By \Cref{rmk:trivial-extension}, it suffices to show that the extension has index $0$. Consider the faithful unital representation $\varrho_E\colon E\to\mc{M}(\mc{K})\cong\bh$ extending the identity on $\mc{K}$. We suppress $\varrho_E$ and view $E$ as a subset of $\bh$ containing $\mc{K}$ and thus, with $\pi\colon \bh\to\qh$ the quotient map, we have that $\pi\circ\alpha=\pi\vert_E$. Fix an orthonormal basis of $\mc{H}$ and consider the anti-$^*$-isomorphism $\mathrm{t}\colon \mc{B}(\mc{H})\to\mc{B}(\mc{H})$ given by $\mathrm{t}(T)=T^\mathrm{tr}$ for this choice of basis. Since $\mathrm{t}(\mc{K})=\mc{K}$ and all automorphisms of $\mc{K}$ are inner, and as $(\mathrm{t}\circ \alpha)\vert_\mc{K}$ is a $^*$-automorphism of $\mc{K}$, there is a unitary $U\in\mc{B}(\mc{H})$  such that
\begin{equation}\label{eq:formula-for-anti}
    \alpha(x)=U\cdot \mathrm{t}(x) \cdot U^*,\quad x\in\mc{K}.
\end{equation}
Now $\mc{K}$ is an essential ideal in $E$ and so \eqref{eq:formula-for-anti} holds for all $x\in E$.
Let $v\in E$ be a partial isometry that lifts the identity map $z\in C(\bb{T})$. Then 
\begin{equation}\label{eq:eqeq}
    \alpha(v)=U\mathrm{t}(v)U^*.
\end{equation}
Since $\pi(\alpha(v))=\pi(v)$, we have that $\alpha(v)-v\in\mc{K}$, and since Fredholm index is invariant under conjugation with a unitary and compact perturbations, \eqref{eq:eqeq} implies that $v$ and $\mathrm{t}(v)$ are both Fredholm operators with equal index, which has to be zero by \Cref{rmk:anti-star-hom-index}. By \Cref{rmk:trivial-extension}, the proof is complete.
\end{proof}

\begin{theorem}\label{thm:spectrum-rigidity}{\normalfont{(\Cref{thm-intro:spectrum-rigidity}).}}
Let $0\to\mc{K}\to E\xrightarrow{\pi_E} C(\mathbb{T})\to0$ be a unital, essential extension. If $(D\subset E)$ is a Cartan sub-$\mathrm{C}^\ast$-algebra, then the spectrum of $D$ is the compactification of $\mathbb{N}$ with corona homeomorphic to either a point, a circle, or a closed arc. If moreover the extension is assumed to be non-trivial, then the last two cases are impossible.
\end{theorem}

\begin{proof}
Let $(D\subset E)$ be a Cartan sub-$\mathrm{C}^\ast$-algebra. By Renault's reconstruction theorem \cite[Theorem~5.9]{Ren08}, there is a second countable, locally compact, Hausdorff, {\'e}tale, topologically principal groupoid $G$ with compact unit space $G^{(0)}$ and a locally compact, Hausdorff twist $\Sigma$ over $G$ such that $(D\subset E)\cong (C(G^{(0)})\subset \mathrm{C}^\ast_\mathrm{r}(G,\Sigma))$. Let $\varphi\colon E\to \mathrm{C}^\ast_\mathrm{r}(G,\Sigma)$ be an isomorphism with $\varphi(D)=C(G^{(0)})$. Since $\{0\}\neq\varphi(\mc{K}) \trianglelefteq \mathrm{C}^\ast_\mathrm{r}(G,\Sigma)$ and since $(C(G^{(0)})\subset\mathrm{C}^\ast_\mathrm{r}(G,\Sigma))$ has the ideal intersection property as a Cartan subalgebra, there is a nonempty open set $U\subset G^{(0)}$ such that $\varphi(\mc{K})\cap C(G^{(0)})= C_0(U)$. By \cite[Remark~3.12]{BrownFullerPittsReznikoff24} $U$ is invariant, and by \cite[Section 5~(i)]{BrownFullerPittsReznikoff24} we have that $\{0\}\ne\mathrm{C}^\ast_\mathrm{r}(G\vert_U,\Sigma\vert_U)\subset\varphi(\mc{K})$. Since $\mc{K}$ is a simple $\mathrm{C}^\ast$-algebra, we have that $\mathrm{C}^\ast_\mathrm{r}(G\vert_U,\Sigma\vert_U)=\varphi(\mc{K})$. 

Since nuclearity is preserved by extensions of $\mathrm{C}^\ast$-algebras, $E$ is nuclear and thus $G$ is amenable by \cite[Theorem~5.4]{Takeishi14}. In particular, by \cite[Theorem~1]{SimsWilliams13} the full and reduced twisted groupoid $\mathrm{C}^\ast$-algebras coincide; we can thus apply \cite[Proposition~4.15]{KwaMeyer23} (along with \cite[Example~4.18]{KwaMeyer23}; cf.\ \cite[Proposition~10.3.2]{SimSzaWil20} for the untwisted case) to conclude that, with $W\coloneqq G^{(0)}\setminus U$ (which is a closed, invariant subset), we have a short exact sequence
\begin{equation}\label{eq:sess-twist}
    \begin{tikzcd}
        0\ar[r]&\mathrm{C}^\ast_\mathrm{r}(G\vert_U,\Sigma\vert_U)\ar[r]&\mathrm{C}^\ast_\mathrm{r}(G,\Sigma)\ar[r,"\pi_W"]&\mathrm{C}^\ast_\mathrm{r}(G\vert_W,\Sigma\vert_W)\ar[r]&0,
    \end{tikzcd}
\end{equation}
where $\pi_W(F)=F\vert_{\Sigma\vert_W}$ for all $F\in C_c(G,\Sigma)$. Thus we obtain an isomorphism
\begin{equation}\label{eq:groupoid-model-circle}
\bar\varphi \colon \mathrm{C}^\ast_\mathrm{r}(G\vert_W,\Sigma\vert_W)\xrightarrow{\cong} C(\mathbb{T})
\end{equation}
that is canonical in the sense that $\bar\varphi\circ\pi_W=\pi_E\circ\varphi^{-1}$. When viewing \eqref{eq:sess-twist} as a unital, essential extension of $C(\bb{T})$ by $\mc{K}$ (that is, when replacing the embedding $\mathrm{C}^\ast_\mathrm{r}(G\vert_U,\Sigma\vert_U)\hookrightarrow\mathrm{C}^\ast_\mathrm{r}(G,\Sigma)$ with its composition from the left with $\mc{K}\xrightarrow{\cong}\mathrm{C}^\ast_\mathrm{r}(G\vert_U,\Sigma\vert_U)$ and replacing the surjection $\pi_W$ with its composition from the right with the isomorphism $\mathrm{C}^\ast_\mathrm{r}(G\vert_W,\Sigma\vert_W)\xrightarrow{\cong}C(\bb{T})$ from \eqref{eq:groupoid-model-circle}) it is strongly isomorphic to our original extension $0\to\mc{K}\to E\xrightarrow{\pi_E}C(\bb{T})\to0$.

By \Cref{lem:twisted-groupoid-abelian-C*alg} and \eqref{eq:groupoid-model-circle} there is a continuous, open surjection $q\colon \mathbb{T}\to W$ such that the canonical copy $(C(W)\subset \mathrm{C}^\ast_\mathrm{r}(G\vert_W,\Sigma\vert_W))$ satisfies
\begin{equation}\label{eq:pair-in-circle}
(C(W)\subset\mathrm{C}^\ast_\mathrm{r}(G\vert_W,\Sigma\vert_W))\cong(\{f\circ q: f\in C(W)\}\subset C(\mathbb{T}))  .
\end{equation}
Now, by \cite[Exercise~9.46(e)]{Nadler92}, there are precisely three possible cases for $W$, namely
\begin{enumerate}[label=(\Roman*)]
    \item\label{it:case1} $W$ is homeomorphic to a circle, or
    \item\label{it:case2} $W$ is homeomorphic to a closed arc, or
    \item\label{it:case3} $W$ is a single point.
\end{enumerate}
Furthermore, since $\mc{K}$ is an essential ideal in $E$ and thus $\mathrm{C}^\ast_\mathrm{r}(G\vert_U,\Sigma\vert_U)\trianglelefteq \mathrm{C}^\ast_\mathrm{r}(G,\Sigma)$ is an essential ideal, we have that $U\subset G^{(0)}$ is a dense subset.

Now $G\vert_U$ is an open subgroupoid of $G$ and so it is topologically principal, since $G$ is. In particular, the pair $(C_0(U)\subset \mathrm{C}^\ast_\mathrm{r}(G\vert_U,\Sigma\vert_U))$ is a Cartan subalgebra, and since $\mathrm{C}^\ast_\mathrm{r}(G\vert_U,\Sigma\vert_U)\cong \mc{K}$, by \Cref{lem:all-masas-in-compacts-are-conjugate} we have that 
\begin{equation}
(C_0(U)\subset \mathrm{C}^\ast_\mathrm{r}(G\vert_U,\Sigma\vert_U))\cong (C_0(\mathbb{N})\subset \mathrm{C}^\ast_\mathrm{r}(\mathbb{N}\times\mathbb{N})),    
\end{equation}
where $\mathbb{N}\times\mathbb{N}$ is the pair groupoid on $\mathbb{N}$ with the discrete topology. By \cite[Proposition~4.15]{Ren08}, $\Sigma\vert_U$ is trivial and $G\vert_U\cong \mathbb{N}\times\mathbb{N}$ as topological groupoids. In particular the open and dense subset $U\subset G^{(0)}$ is countable and discrete (with the subspace topology), and its complement $W$ is homeomorphic to either a point, a circle or a closed arc, and so $G^{(0)}$ has the desired form.

We now turn to the second part of the statement, namely that cases \ref{it:case1} and \ref{it:case2} cannot occur if the extension is assumed to be non-trivial.

\noindent\textit{Claim 1}: If the extension is non-trivial, then case \ref{it:case1} is impossible.

\begin{proof}[Proof of Claim 1] Let $\eta\colon W\xrightarrow{\cong}\bb{T}$ be a homeomorphism. By \eqref{eq:groupoid-model-circle}, the Gelfand map of the canonical sub-$\mathrm{C}^\ast$-algebra $(C(W)\subset \mathrm{C}^\ast_\mathrm{r}(G\vert_W,\Sigma\vert_W))$ is identified with a continuous map $q\colon \bb{T}\to W$ and so $\eta\circ q\colon\bb{T}\to\bb{T}$ can be lifted to a continuous map $\tilde{q}\colon\bb{R}\to\bb{R}$ (i.e.\ $\eta\circ q(e^{2\pi i t})=e^{2\pi i\tilde{q}(t)}$ for all $t\in\bb{R}$) such that if $d\coloneqq\mathrm{wind}(\eta\circ q)\in\bb{Z}$ (cf.\ \Cref{def:winding-number}), we have that
\begin{equation}
\tilde{q}(t+1)=\tilde{q}(t)+d,\quad t\in\bb{R}.    
\end{equation}
By \Cref{lem:twisted-groupoid-abelian-C*alg}, $q$ is an open map, and we claim that this implies that $d\ne0$. Indeed, if $d=0$, then $\tilde{q}$ is a periodic map, and in particular there is $t_0\in\bb{R}$ such that $\tilde{q}(t_0)\le \tilde{q}(t)$ for all $t\in\bb{R}$. Let $\tilde{I}\subset\bb{R}$ be an open interval containing $t_0$ such that both $\tilde{I}$ and $\tilde{q}(\tilde{I})$ have length strictly less than $1$. Consider the open arc $I\coloneqq\{e^{2\pi i t}: t\in \tilde{I}\} \subset\bb{T}$ around $e^{2\pi i t_0}$. Then $(\eta\circ q)(I)=\{e^{2\pi i \tilde{q}(t)}: t\in\tilde{I}\}$, which is not open. This is a contradiction, so $d\ne0$. Thus viewing the canonical subalgebra $C(W)\subset\mathrm{C}^\ast_\mathrm{r}(G\vert_W,\Sigma\vert_W)$ as a subalgebra of $C(\bb{T})$, we see that it contains a unitary $\eta\circ q$ with non-zero winding number. Since $(C(W)\subset \mathrm{C}^\ast_\mathrm{r}(G\vert_W,\Sigma\vert_W))\cong(\pi_E(D)\subset\pi_E(E))$, there is $x\in D$ such that $\pi_E(x)$ is identified with $\eta\circ q$ (in particular, $\pi_E(x)$ is a unitary in $C(\bb{T})$ with non-zero winding number). By \Cref{prop:fredholm-index-lifts}, $x$ is a Fredholm operator with $\mathrm{ind}_\Phi(x)=d\cdot \mathrm{ind}(E)\ne 0$. At the same time $x\in D$ and so $x$ is normal, thus $\mathrm{ind}_\Phi(x)=0$, which is a contradiction.
\renewcommand{\qedsymbol}{$\blacksquare$}
\end{proof}

\textit{Claim 2}: If the extension is non-trivial, then case \ref{it:case2} is impossible.

\begin{proof}[Proof of Claim 2]

Assume ad absurdum that $W$ is homeomorphic to $[0,1]$. By \eqref{eq:groupoid-model-circle} and the second part of \Cref{lem:twisted-groupoid-abelian-C*alg} together with \Cref{lem:cts-open-surjection-circle}~(iii), we have that $\Sigma\vert_W$ is trivial, so the abelian group bundle $G\vert_W$ is such that $\mathrm{C}^\ast_\mathrm{r}(G\vert_W)\cong C(\bb{T})$, i.e.\ the dual bundle of $G\vert_W$ is homeomorphic to $\bb{T}$. By \Cref{prop:only-gpm}, $G\vert_W$ is isomorphic to either $\Gamma_-$ or $\Gamma_+$. By \Cref{prop:gluings-gpm-on-pair-alltwiststrivial}, in either case $\Sigma$ is trivial. Therefore, \eqref{eq:sess-twist} induces a short exact sequence
\begin{equation}\label{eq:sess-no-twist}
    \begin{tikzcd}
        0\ar[r]&\mathrm{C}^\ast_\mathrm{r}(G\vert_U)\ar[r]&\mathrm{C}^\ast_\mathrm{r}(G)\ar[r,"\pi_W"]&\mathrm{C}^\ast_\mathrm{r}(G\vert_W)\ar[r]&0.
    \end{tikzcd}
\end{equation}
Just as for \eqref{eq:sess-twist}, the short exact sequence \eqref{eq:sess-no-twist} can be viewed as a unital essential extension of $C(\bb{T})$ by $\mc{K}$, and as such it is strongly isomorphic to $0\to\mc{K}\to E\xrightarrow{\pi_E}C(\bb{T})\to0$.  By \Cref{prop:anti-iso}, if we show that there is an anti-$^*$-isomorphism $\alpha\colon \mathrm{C}^\ast_\mathrm{r}(G)\to\mathrm{C}^\ast_\mathrm{r}(G)$ such that $\alpha(\mathrm{C}^\ast_\mathrm{r}(G\vert_U))=\mathrm{C}^\ast_\mathrm{r}(G\vert_U)$ and such that $\pi_W\circ\alpha=\pi_W$, then we reach a contradiction.

To that end, consider the map $\alpha\colon C_c(G)\to C_c(G)$ given by
\begin{equation}\label{eq:def-alpha}
C_c(G)\ni f=[\gamma\mapsto f(\gamma)]\longmapsto [\gamma\mapsto f(\gamma ^{-1})]\eqqcolon \alpha(f)\in C_c(G).    
\end{equation}
It is immediate that $\alpha$ is an anti-$^*$-homomorphism in the sense that it is linear, $^*$-preserving and satisfies $\alpha(f*g)=\alpha(g)*\alpha(f)$ for all $f,g\in C_c(G)$. By \cite[Theorem~2.1]{BussSims21}, it is also isometric for $\|\cdot\|_{\mathrm{C}^\ast_\mathrm{r}(G)}$, and thus it extends to an anti-$^*$-isomorphism $\mathrm{C}^\ast_\mathrm{r}(G)\to\mathrm{C}^\ast_\mathrm{r}(G)$, which we again denote by $\alpha$. It is clear by definition that $\alpha$ maps $\mathrm{C}^\ast_\mathrm{r}(G\vert_U)$ onto itself (as $G\vert_U$ is invariant), so it induces a map $\bar{\alpha}\colon \mathrm{C}^\ast_\mathrm{r}(G\vert_W)\to\mathrm{C}^\ast_\mathrm{r}(G\vert_W)$ satisfying $\bar\alpha\circ\pi_W = \pi_W\circ\alpha$. Since $\pi_W(f)\in C_c(G\vert_W)$ is simply the restriction $f\vert_{G\vert_W}$ for all $f\in C_c(G)$, and since $G\vert_W$ is a bundle of abelian $2$-periodic groups and so $\gamma=\gamma^{-1}$ for all $\gamma\in G\vert_W$, it follows by \eqref{eq:def-alpha} that $\bar{\alpha}=\mathrm{id}_{\mathrm{C}^\ast_\mathrm{r}(G\vert_W)}$ as desired.
\renewcommand{\qedsymbol}{$\blacksquare$}
\end{proof}
This completes the proof.
\end{proof}

\begin{corollary}\label{cor:no-diagonals-nontriv}
Let $0\to\mc{K}\to E\xrightarrow{\pi_E}C(\bb{T})\to0$ be a unital, essential extension that is non-trivial. Then $E$ admits no $\mathrm{C}^\ast$-diagonal.   
\end{corollary}
\begin{proof}
One verifies that quotients of $\mathrm{C}^\ast$-diagonals have the unique extension property, and so if $(D\subset E)$ is a $\mathrm{C}^\ast$-diagonal, then $(\pi_E(D)\subset C(\bb{T}))$ has the unique extension property. By \cite[p.\ 311]{Anderson79}, $\pi_E(D)$ is a masa in $C(\bb{T})$ and so $\pi_E(D)=C(\bb{T})$. In particular, the spectrum of $\pi_E(D)$ is homeomorphic to $\bb{T}$, and since the extension is non-trivial, this contradicts \Cref{thm:spectrum-rigidity}.
\end{proof}

Regarding a trivial extension, we prove in the following theorem that the compactification of $\bb{N}$ with corona $[0,1]$ (resp.\ $\bb{T}$) appears as the spectrum of a Cartan (resp.\ diagonal) there (cf.\ \Cref{thm-intro:trivial-extension}). We have not attempted an exhaustive description of the conjugacy classes of Cartan subalgebras with such spectra in a trivial extension.

\begin{theorem}\label{prop:cartans-triv}
Let $0\to\mc{K}\to E\to C(\bb{T})\to0$ be a unital, essential, trivial extension. If $X$ is the compactification of $\bb{N}$ with corona $[0,1]$ (resp.\ $\bb{T}$), then there is a Cartan subalgebra (resp.\ diagonal) $(D\subset E)$ with spectrum homeomorphic to $X$. 
\end{theorem}

\begin{proof}
Let $X$ be the compactification of $\bb{N}$ with corona $\bb{T}$ and consider the groupoid $G_X$ that algebraically is the disjoint union $\bb{N}\times\bb{N} \sqcup \bb{T}$ where every $\zeta\in\bb{T}$ is a unit. Let $\mc{B}_0$ be a basis for the topology of $X$. Consider the collection $\mc{B}$ of subsets of $G_X$ consisting of all singletons $\{(n,m)\}$ $(n,m\in\bb{N}$) and all sets of the form 
\begin{equation}
\{(n,n):n\in U\cap\bb{N}\}\sqcup(U\cap \bb{T}),\quad U\in\mc{B}_0.    
\end{equation}
One checks that $\mc{B}$ is a basis for a groupoid topology that makes $G_X$ locally compact, Hausdorff and {\'e}tale, and $G_X^{(0)}$ is homeomorphic to $X$. Note that $G_X$ is principal, so $(C(X)\subset \mathrm{C}^\ast_\mathrm{r}(G_X))$ is a $\mathrm{C}^\ast$-diagonal. The subgroupoid $\bb{N}\times\bb{N}$ is dense and open in $G_X$ and its complement is $\bb{T}$, thus $\mathrm{C}^\ast_\mathrm{r}(G_X)$ is a unital, essential extension of $C(\bb{T})$ by $\mc{K}$ (see the first paragraph of the proof of \Cref{thm:onept-cartans-classification} for more details) that is also trivial, by \Cref{cor:no-diagonals-nontriv}.

Let $X$ be the compactification of $\bb{N}$ with corona $[0,1]$. We first note that there is a continuous involution $\varphi\colon X\to X$ such that $\varphi\vert_{[0,1]}=\mathrm{id}_{[0,1]}$ and $n\neq\varphi(n)\in\bb{N}$ for all $n\in\bb{N}$. Indeed, by \cite[Theorem~3]{Terasawa97}, it suffices to find such a $\varphi$ for the space
\begin{equation}
    Y = \{(t,0):t\in[0,1]\}\cup\{(t_n,\tfrac{1}{n+1}):n\in\bb{N}\}\cup\{(t_n,-\tfrac{1}{n+1}): n\in\bb{N}\}\subset\bb{R}^2
\end{equation}
(with the subspace topology of $\bb{R}^2$), where $(t_n)_{n\in\bb{N}}\subset[0,1]$ is a sequence that is dense in $[0,1]$ (clearly, $Y$ is a compactification of $\bb{N}$ with corona $[0,1]$). The map $\varphi(x,y)=(x,-y)$ has the desired properties. We define a groupoid $G_{X,-}$ as follows: algebraically, $G_{X,-}$ is the disjoint union $\bb{N}\times\bb{N}\sqcup \Gamma_-$, where $\Gamma_-$ is the (algebraic) group bundle of \Cref{example:Gpm-bundles-minus}. Let $\mc{B}_0$ be a basis for the topology on $X$ and let $\varphi\colon X\to X$ be as above. Let $\mc{B}$ be the collection of subsets of $G_{X,-}$ consisting of all singletons $\{(n,m)\}$ ($n,m\in\bb{N}$), all sets of the form 
\begin{equation}
\{(n,n): n\in U\cap \bb{N}\}\sqcup\{e_s: s\in U\cap [0,1]\},\quad U\in\mc{B}_0    
\end{equation}
and
\begin{equation}
\{(\varphi(n),n):n\in U\cap \bb{N}\}\sqcup\{\alpha_s:s\in U\cap(0,1)\},\quad U\in\mc{B}_0.
\end{equation}
Then $\mc{B}$ is a basis for a groupoid topology that makes $G_{X,-}$ locally compact, Hausdorff and {\'e}tale, and $G_{X,-}^{(0)}$ is homeomorphic to $X$. Moreover, the subgroupoid $\bb{N}\times\bb{N}$ is open and dense in $G_{X,-}$ and so $G_{X,-}$ is topologically principal, thus $(C(X)\subset \mathrm{C}^\ast_\mathrm{r}(G_{X,-}))$ is a Cartan subalgebra. Moreover, the complement of $\bb{N}\times\bb{N}$ is isomorphic (as a topological groupoid this time) to the bundle $\Gamma_-$, therefore $\mathrm{C}^\ast_\mathrm{r}(G_{X,-})$ is a unital essential extension of $\mathrm{C}^\ast_\mathrm{r}(\Gamma_-)\cong C(\bb{T})$ by $\mc{K}$, which is also trivial, by \Cref{thm:spectrum-rigidity}.
\end{proof}

\section{Parametrization of Cartan subalgebras with spectrum \texorpdfstring{$\mathbb{N}^{(+)}$}{N+}}
\label{sec:one-point-cartan-classification}

\noindent We begin with a description of the so-called \emph{near symmetric group} (see \cite{Cornulier19}) which we use to parametrize the conjugacy classes of Cartan subalgebras with spectrum $\bb{N}^{(+)}$ in unital essential extensions of $C(\bb{T})$ by the compacts.

Let $X$ be a countably infinite set and consider the set $\mathcal{S}_X$ of all bijections $f\colon A\to B$ where $A,B\subset X$ are cofinite subsets (i.e.\ $X\setminus A$ and $X\setminus B$ are both assumed to be finite). For $f\in\mathcal{S}_X$, let $\dom(f)$ and $\ran(f)$ respectively denote the domain and range of $f$. We define an equivalence relation $\sim$ on $\mathcal{S}_X$ as $f\sim g$ if and only if there is a cofinite subset $E\subset\dom(f)\cap\dom(g)$ such that $f(n)=g(n)$ for all $n\in E$. Equipped with the operation
\begin{equation}
[f]\cdot[g]\coloneqq [f\circ g],\quad f,g\in\mathcal{S}_X,
\end{equation}
$\mc{S}_X/\sim$ becomes a group, which we call the \emph{near symmetric group} of $X$ and denote by $\mathrm{Sym}^\ast(X)$.

The map $\mathrm{ind}\colon\mathrm{Sym}^\ast(X)\to\mathbb{Z}$ given by $[f]\mapsto|X\setminus\dom(f)|-|X\setminus\ran(f)|$ is called the \emph{index map} and is a well-defined surjective group homomorphism.

For the remainder of the section, we take $X=\mathbb N$ and we
associate to each $[f]\in\mathrm{Sym}^{*}(\mathbb N)$ a
topological groupoid whose unit space is $\mathbb N^{(+)}=\bb{N}\sqcup\{\infty\}$,
the one-point compactification of the discrete space $\mathbb N$. Algebraically, each of these groupoids is the disjoint union of the pair groupoid $\bb{N}\times\bb{N}$ (cf.\ \cite[Example~8.1.10]{SimSzaWil20}) with a copy of $\bb{Z}$, i.e.\
\[
G_{\mathrm{alg}}
 \coloneqq
 (\mathbb N\times\mathbb N)\sqcup\mathbb Z_\infty,
\]
where $\mathbb Z_\infty=\{k_\infty:k\in\mathbb Z\}$ is just a copy of $\mathbb Z$ (in the rest of the section, we mostly retain the index $\infty$ to avoid confusion, but we suppress it at times when the context is clear to lighten the notation).

Let us now describe the topology associated to some $[f]\in\mathrm{Sym}^{*}(\mathbb N)$. We consider a
representative $f\colon A\to B$
between cofinite subsets $A, B \subset \mathbb N$. For $k\in\bb{N}$, $f^k\coloneqq f\circ\dots\circ f$ ($k$ times) is again a bijection between cofinite subsets of
$\mathbb N$ where we interpret $f^0$ as the identity map on $\bb{N}$ and for $k<0$ put $f^k=(f^{-1})^{|k|}$. For $E\subset\mathbb N$ cofinite, define
\begin{equation}\label{eq:basis-set}
U_f(k,E)
 \coloneqq
 \{k_\infty\}
 \sqcup
 \bigl\{
   (f^k(n),n):
   n\in\dom(f^k)\cap E
 \bigr\}.
\end{equation}
Then, the collection
\begin{equation*}
\mathcal B_f
 \coloneqq
 \bigl\{
   \{(m,n)\}:(m,n)\in\mathbb N\times\mathbb N
 \bigr\}
 \,\cup\,
 \bigl\{
   U_f(k,E):
   k\in\mathbb Z,\ E\subset \mathbb N\text{ cofinite}
 \bigr\}    
\end{equation*}
is a basis for a topology on $G_\mathrm{alg}$.

\begin{remark}
We observe the following.
\begin{enumerate}[label=(\roman*)]
    \item A net $\{(m_i,n_i)\}_i\subset\bb{N}\times\bb{N}$ converges to $k_\infty\in\bb{Z}_{\infty}$ if and only if $n_i\to\infty$ and $m_i=f^k(n_i)$ eventually. In particular this shows that the unit space becomes the one-point compactification of $\bb{N}$ (with $0_\infty$ corresponding to the attached point).
    \item This topology is independent of the choice of representative of
$[f]$. Indeed, if $f\sim g$, then $f^k\sim g^k
$ for $k\in\mathbb Z$ and
consequently, for every $k\in\mathbb Z$, the maps $f^k$ and $g^k$
differ at only finitely many values. The neighborhood bases defined
by the sets $\{U_f(k,E)\}_{k,E}$ and $\{U_g(k,E)\}_{k,E}$ therefore determine the same topology on $G_{\mathrm{alg}}$. 
\end{enumerate}
\end{remark}

We now show that the groupoid operations of $G_{\mathrm{alg}}$ are continuous with respect to the topology defined by some $[f]\in\mathrm{Sym}^\ast(\bb{N})$. The resulting topological groupoid will therefore be denoted by $G_{[f]}$.

\begin{lemma}\label{lem:near-permutation-groupoid-basic-properties}
For $[f]\in\operatorname{Sym}^{*}(\mathbb N)$, the topology
described above makes $G_{[f]}$ a second countable, locally
compact, {\'e}tale and topologically principal topological groupoid. Its
unit space is homeomorphic to $\mathbb N^{(+)}$, and
$\mathbb N\subset G_{[f]}^{(0)}$ is open, dense and invariant.
Moreover,
\[
G_{[f]}\vert_{\mathbb N}\cong\mathbb N\times\mathbb N,
\qquad
G_{[f]}\vert_{\{\infty\}}\cong\mathbb Z,
\]
and every set $U_f(k,E)$, where $k \in \mathbb Z$ and $E \subset \mathbb N$ is cofinite, is a compact open bisection.
\end{lemma}

\begin{proof}
We first note that inversion is continuous, since if $k\in\mathbb Z$ and $E\subset\mathbb N$ is cofinite, we have that  $U_f(k,E)^{-1} = U_f(-k, E^\prime)$ where 
$E^\prime \coloneqq  f^k(\dom(f^k)\cap E)$ which is also cofinite. As for multiplication, since $\bb{N}\times\bb{N}$ is discrete, we only need to show continuity at a composable pair of the form $(k_\infty,\ell_\infty)$ for $ k,\ell\in\mathbb Z$. Let $H\subset\mathbb N$ be cofinite, so that
$U_f(k+\ell,H)$ is a neighborhood of
$ k_\infty\cdot \ell_\infty=(k+\ell)_\infty. $
Note that in the near symmetric group, we have
$ [f^k\circ f^\ell]=[f^{k+\ell}]$ and therefore, there is a cofinite subset $D\subset\mathbb N$ which satisfies
$D\subset\dom(f^{k+\ell})\cap H$, $D\subset\dom(f^\ell)$, $f^\ell(D)\subset\dom(f^k)$ and $f^k(f^\ell(n))=f^{k+\ell}(n)$ for all $ n\in D.$
Set $E_\ell:= D$ and $ E_k \coloneqq f^\ell(D)$ which also is cofinite.
We then have $U_f(k,E_k)\,U_f(\ell,E_\ell)
 \subset U_f(k+\ell,H)$
which shows continuity at $(k_\infty, \ell_\infty).$

As for the unit space, for a cofinite
$E\subset\mathbb N$, we have
$
U_f(0,E)
 =
 \{0_\infty\}
 \sqcup
 \{(n,n):n\in E\},
$
as $f^0=\mathrm{id}_{\mathbb N}$. Under the identification
$
0_\infty\longleftrightarrow\infty,$ and $
(n,n)\longleftrightarrow n,
$ these are precisely the cofinite neighborhoods of $\infty$ in
$\mathbb N^{(+)}$. Also, every finite unit is isolated, so
$ G_{[f]}^{(0)}\cong\mathbb N^{(+)}$.

To see that $G_{[f]}$ is {\'e}tale, since $\bb{N}\times\bb{N}$ is discrete, it suffices to find an open neighborhood of $k_\infty$ (for $k\in\bb{Z}$) where $\mathsf{s}$ and $\mathsf{r}$ restrict to homeomorphisms onto their images. For $E\subset \bb{N}$ cofinite, $\mathsf{s}(U_f(k,E)) = \{\infty\}\sqcup (\dom(f^k)\cap E)$ and $\mathsf{r}(U_f(k,E)) = \{\infty\}\sqcup f^k(\mathrm{dom}(f^k)\cap E)$, which are
both open neighborhoods of $\infty$ in
$\mathbb N^{(+)}$ and it is clear that both $\mathsf{s}\vert_{U_f(k,E)}$ and $\mathsf{r}\vert_{U_f(k,E)}$ are homeomorphisms; 
thus $G_{[f]}$ is {\'e}tale (and $U_f(k,E)$ is an open bisection).

Since each $U_f(k,E)$ is homeomorphic to its source set which is compact, and since $\bb{N}\times\bb{N}$ is discrete, the topology on $G_{[f]}$ is locally compact, and moreover it is clearly second countable.
By definition the subset $\mathbb N$ of $G_{[f]}^{(0)}$ is invariant and $ G_{[f]}\vert_{\mathbb N}= \mathbb N\times\mathbb N$. It is open because all its points are isolated, it is dense in
$G_{[f]}^{(0)}\cong\mathbb N^{(+)}$ and $
G_{[f]}\vert_{\{\infty\}} = \mathbb Z_\infty  \cong\mathbb Z$.

Finally, every unit $n\in\mathbb N$ has trivial isotropy,
whereas the isotropy group at $\infty$ is $\mathbb Z$. Hence the set
of units with trivial isotropy is precisely $\mathbb N$, which is dense in $G_{[f]}^{(0)}$, and so $G_{[f]}$ is topologically principal.
\end{proof}

\begin{definition}\label{def:aperiodic}
We say that $[f]\in\mathrm{Sym}^{*}(\mathbb N)$ is \emph{aperiodic} when for all $k>0$, $f$ has finitely many cycles of length $k$; equivalently, for every $k\in\mathbb Z\setminus\{0\}$, the set
\begin{equation}
\mathrm{Fix}(f^k)
 \coloneqq
 \{n\in\dom(f^k):f^k(n)=n\}    
\end{equation}
is finite. This condition is independent of the chosen representative
of $[f]$. We write $\mathrm{Sym}^{*}_{\mathrm{ap}}(\mathbb N)$ for the set of aperiodic elements of
$\mathrm{Sym}^{*}(\mathbb N)$.
\end{definition}

Aperiodicity is precisely the condition ensuring that the topology
defined above is Hausdorff.
\begin{lemma}\label{lem:near-permutation-groupoid-Hausdorff}
For $[f]\in\mathrm{Sym}^{*}(\mathbb N)$, $G_{[f]}$ is
Hausdorff if and only if $[f]$ is aperiodic.
\end{lemma}

\begin{proof}
By definition, it is clear that elements of $\bb{N}\times\bb{N}$ can be separated with disjoint open sets from one another and from any $k_\infty\in\bb{Z}_\infty$, so we determine when two distinct elements $k_\infty,\ell_\infty\in\mathbb Z_\infty$ can be separated by open neighborhoods. If $[f]$ is aperiodic, then 
$f^{k-\ell}(n)=n$ only for finitely many $n$, so we also have that $f^k(n)=f^\ell(n)$ for finitely many $n$. We can thus find a cofinite set $E\subset\bb{N}$ such that $U_f(k,E)\cap U_f(\ell,E)=\emptyset$. 
If on the other hand $[f]$ is not aperiodic, then there is some $k\ne0$ such that $\mathrm{Fix}(f^k)$ is infinite, and so
every neighborhood of $k_\infty$ has non-empty intersection with every neighborhood of $0_\infty$, whence $G_{[f]}$ is not Hausdorff.
\end{proof}

\begin{lemma}\label{lem:one-point-groupoid-twist-trivial}
Let $[f]\in\mathrm{Sym}_{\mathrm{ap}}^{*}(\mathbb N)$ and let $\Sigma\xrightarrow{\pi}G_{[f]}$ be a locally compact, Hausdorff twist over $G_{[f]}$. Then $\Sigma$ is trivial.
\end{lemma}
\begin{proof}
The main strategy is similar to the proof of \Cref{prop:gluings-gpm-on-pair-alltwiststrivial}. Since $G_{[f]}^{(0)}$ is totally disconnected, by \cite[Corollary~3.5]{Bonicke21} $\Sigma$ is induced by some $\sigma\in Z_{\mathrm{cts}}^2(G_{[f]},\bb T)$. Since $H^2_{\mathrm{cts}}(\bb{N}\times\bb{N},\bb{T})=0$ and $H^2_{\mathrm{cts}}(\bb{Z},\bb{T})=0$, let
\begin{equation*}
b_{\mathbb N \times \mathbb N}\colon\mathbb N\times\mathbb N\longrightarrow\bb T
\qquad\text{and}\qquad
b_\infty\colon\mathbb Z_\infty\longrightarrow\bb T    
\end{equation*}
be such that $b_{\mathbb N \times \mathbb N}\vert_{(\bb{N}\times\bb{N})^{(0)}}=1$ and $b_\infty(0)=1$, and
\begin{equation}
\sigma\vert_{(\mathbb N\times\mathbb N)^{(2)}}
 =
\partial b_{\mathbb N \times \mathbb N}
\qquad\text{and}\qquad
\sigma\vert_{\mathbb Z_\infty^{(2)}}
 =
\partial b_\infty.    
\end{equation}
While $\sigma = \partial(b_{\mathbb N \times \mathbb N}\sqcup b_\infty)$, the map $b_{\bb{N}\times\bb{N}}\sqcup b_\infty$ need not be continuous on $G_{[f]}$ (at $\bb{Z}$, in particular). We aim to find an appropriate $a\colon\bb{N}\to\bb{T}$ such that, with $b_{\bb{N}\times\bb{N}}^{(a)}$ as in \eqref{eq:modified-coboundary}, $b_{\bb{N}\times\bb{N}}^{(a)}\sqcup b_\infty$ is continuous. Since $\partial b_{\bb{N}\times\bb{N}}^{(a)}=\partial b_{\bb{N}\times\bb{N}}$, this suffices to conclude that $\sigma$ is a continuous coboundary.

To that end we consider the representative $f\colon \dom(f)\to \ran(f)$ where $\dom(f),\ran(f)\subset\mathbb N$ are cofinite. Set $\lambda_n\coloneqq b_{\mathbb N \times \mathbb N}(f(n),n), $ for $n\in \dom(f),$ and $ \lambda\coloneqq b_\infty(1).$ We claim that it suffices to find $a\colon\mathbb N\to\bb T$ such that
\begin{equation}\label{eq:limit-correction}
\lim_{n\to\infty}\lambda_n\cdot \frac{a(f(n))}{a(n)}
=\lambda.
\end{equation}
Indeed, suppose that such an $a\colon\bb{N}\to\bb{T}$ has been obtained and let us show that
\begin{equation}\label{eq:limit-all-powers}
\lim_{n\to\infty}b^{(a)}_{\mathbb N \times \mathbb N}(f^k(n),n) =  b_\infty(k),\quad k\in\bb{Z}.
\end{equation}
For $k=0$ this is obvious since both sides are equal to $1$, and for $k=1$ this is precisely \eqref{eq:limit-correction}. Assume \eqref{eq:limit-all-powers} has been proved for some $k\ge1$ and for $n\in\operatorname{dom}(f^{k+1})$ (which is cofinite in $\bb{N}$), put $\alpha_n=(f^{k+1}(n),f^k(n))$ and $
\beta_n=(f^k(n),n).$
Then
\begin{equation}
\alpha_n\to 1,
\qquad
\beta_n\to k,
\qquad
\alpha_n\beta_n=(f^{k+1}(n),n)
 \to k+1    
\end{equation}
and using that $\sigma\vert_{(\bb{N}\times\bb{N})^{(2)}}=\partial b_{\bb{N}\times\bb{N}}^{(a)}$ and that $\sigma$ is continuous, we have that
\begin{align*}
b^{(a)}_{\mathbb N \times \mathbb N}(f^{k+1}(n),n) &= b^{(a)}_{\mathbb N \times \mathbb N}(\alpha_n\beta_n) \\
 &= 
\frac{
b^{(a)}_{\mathbb N \times \mathbb N}(\alpha_n)\cdot b^{(a)}_{\mathbb N \times \mathbb N}(\beta_n)}
{\sigma(\alpha_n,\beta_n)} \\ 
& \longrightarrow \frac{
b_\infty(1) \cdot b_\infty(k)}
{\sigma(1,k)}  = b_\infty (k+1).
\end{align*}
 By induction, $\eqref{eq:limit-all-powers}$ is true for all $k\ge1$. Similarly, for $n\in\mathrm{dom}(f)$,
\begin{align*}
b^{(a)}_{\mathbb N \times \mathbb N}(n,f(n)) &= \frac{b^{(a)}_{\mathbb N \times \mathbb N}(n,n)}{b^{(a)}_{\mathbb N \times \mathbb N}(f(n),n)}\cdot \sigma((n,f(n)),(f(n),n))  \\ 
&\longrightarrow \frac{b_\infty(0)}{b_\infty(1)} \cdot \sigma(-1,1) = b_\infty(-1).
\end{align*}
After eventually writing $m = f(n)$, this gives $b^{(a)}_{\mathbb N \times \mathbb N}(f^{-1}(m),m) \to b_\infty(-1) $ and shows the claim for $k = -1$.
Applying the preceding induction argument to $f^{-1}$ proves \eqref{eq:limit-all-powers} for every negative integer $k$. This proves the claim.

It remains to define $a\colon\bb{N}\to\bb{T}$ so that \eqref{eq:limit-correction} is satisfied. By considering the orbits of $f$, we note that each infinite orbit can be enumerated in one of the following forms for some $n_0\in\mathrm{dom}(f)\cup\mathrm{ran}(f)$:
\begin{enumerate}[label=(\roman*)]
    \item\label{it:inf1} $\{n_0,f(n_0),f^2(n_0),\dots\}$ (forward rays),
    \item\label{it:inf2} $\{\dots,f^{-2}(n_0),f^{-1}(n_0),n_0\}$ (backward rays),
    \item\label{it:inf3} $\{\dots, f^{-2}(n_0),f^{-1}(n_0),n_0,f(n_0),f^2(n_0),\dots\}$ (bi-infinite rays).
\end{enumerate}
As for finite orbits, each of these is enumerated in one of the following forms for some $n_0\in \bb{N}$, $L\ge0$:
\begin{enumerate}[label=(\roman*)]
\setcounter{enumi}{3}
    \item\label{it:fin1} $\{n_0,f(n_0),\dots, f^L(n_0)\}$, $f^L(n_0)\not\in\mathrm{dom}(f)$ (segments of length $L+1$)
    \item\label{it:fin2} $\{n_0,f(n_0),\dots, f^L(n_0)\}$, $f^{L+1}(n_0)=n_0 \in \mathrm{dom}(f)$ (cycles of length $L+1$).
\end{enumerate}
On the finite set $\mathbb N\setminus \bigl(\dom(f)\cup\ran(f)\bigr)$, set $a(n)\coloneqq 1$. On each orbit of the form \ref{it:inf1}--\ref{it:fin1}, we set $a(n_0)\coloneqq 1$. For $k\ge 1$ in orbits of the form \ref{it:inf1} or \ref{it:inf3}, and for $L\ge k\ge 1$ in orbits of the form \ref{it:fin1}, we recursively define $a(f^k(n_0))\coloneqq \lambda\cdot \lambda_{f^{k-1}(n_0)}^{-1} \cdot a(f^{k-1}(n_0))$. For $k\le -1$ in orbits of the form \ref{it:inf2} or \ref{it:inf3}, we recursively define $a(f^k(n_0))\coloneqq \lambda^{-1}\cdot\lambda_{f^{k}(n_0)}\cdot  a(f^{k+1}(n_0))$. In particular this defines the map $a$ everywhere except cycles of finite length, and, by definition, for any $n\in\dom(f)$ so that $n$ (and thus also $f(n)$) does not belong to a cycle of finite length, we have that
\begin{equation}\label{eq:exact-limit-nonperiodic}
\lambda_n\frac{a(f(n))}{a(n)}
 =
\lambda.
\end{equation}

It remains to define $a$ on cycles of finite length. For each finite cycle choose one $n_0\in\mathrm{dom}(f)$, and denote its length by $L+1$. One could naively define $a(f^j(n_0))\coloneqq a'_j$ by recursively setting $a'_0=1$ and $a'_{j} = \lambda\cdot \lambda_{f^{j-1}(n_0)}^{-1} a'_{j-1}$ for $1\le j\le L$. While then \eqref{eq:exact-limit-nonperiodic} is satisfied for $n=n_0,f(n_0),\dots f^{L-1}(n_0)$, for $n=f^L(n_0)$ the quantity $\lambda_{f^L(n_0)} \tfrac{a_0'}{a'_L} = \lambda_{f^L(n_0)}\cdot \tfrac{1}{a'_L}$ may not be equal to $\lambda$.  Setting $\delta\coloneqq \lambda_{f^L(n_0)} \cdot (a'_L \cdot \lambda)^{-1}\in\bb{T}$ for the defect and writing $\delta =e^{2\pi it}$ for some $t\in[0,1]$, set $\zeta = e^{2\pi it/(L+1)}$, and note that $\zeta^{L+1}=\delta$, and $|\zeta-1|<2\pi(L+1)^{-1}$. We then define $a(f^j(n_0))\coloneqq a'_j \cdot \zeta^j$ for $j=0,\dots,L$, and thus
\begin{equation}\label{eq:cycles-taken-careof}
    |\lambda_n \cdot \tfrac{a(f(n))}{a(n)}-\lambda|<\tfrac{2\pi}{L+1},\quad n=n_0,f(n_0),\dots, f^L(n_0).
\end{equation}
Given $\varepsilon >0$ there is $L_0 \in \mathbb N$ such that $\tfrac{2\pi}{L_0+1}<\varepsilon$, and since $[f]$ is aperiodic, let $N_0 \ge1$ be such that $\bb{N}\setminus\{0,\dots N_0-1\}\subset\dom(f)$ and if $n \ge N_0$ belongs to a cycle of finite length, that length is at least $L_0+1$. By \eqref{eq:cycles-taken-careof} and \eqref{eq:exact-limit-nonperiodic} we have that $|\lambda_n\cdot \tfrac{a(f(n))}{a(n)}-\lambda|<\varepsilon$ for all $n\ge N_0$. This establishes \eqref{eq:limit-correction}.
\end{proof}

\begin{notation}
We denote by $\mc{E}$ the collection of $\mathrm{C}^\ast$-algebras that fit in the middle slot of a unital, essential extension of $C(\bb T)$ by $\mc K$, and for $n\in\bb{Z}$ let $E_n\in\mc{E}$ be a $\mathrm{C}^\ast$-algebra fitting as the middle term of such an extension with index $n$ (for example, for $n\ne 0$ one can consider $E_n=\mathrm{C}^\ast(\mc{K},S^{|n|})\subset\bh$ where $S$ is a unilateral shift,\footnote{If $\pi\colon E_n\to E_n/\mc{K}$ is the quotient map then $E_n/\mc{K}=\mathrm{C}^\ast(\pi(S^{|n|}))$, and one views this as $C(\bb{T})$ by identifying $\mathrm{id}_{\bb{T}}=z\in C(\bb{T})$ with $\pi(S^{|n|})$ if $n<0$, or with $\pi((S^\ast)^{|n|})$ if $n>0$.} and for $n=0$ consider $E_0=\mathrm{C}^\ast(\mc{K},u)\subset\bh$, where $u$ is a unitary with full spectrum).
\end{notation}

\begin{remark}
By \Cref{prop:extensions-index-middle-terms,prop:bdf}, every $\mathrm{C}^\ast$-algebra in $\mathcal E$ is isomorphic to some $E_n$. In fact, $E_m\cong E_n$ only if $\vert m\vert =\vert n \vert$. Indeed, viewing both $E_n$ and $E_m$ inside $\bh$, since $\mc{K}$ is simple and an essential ideal, it is the minimal ideal in both $E_n$ and $E_m$, thus any isomorphism $\varphi\colon E_m\to E_n$ must preserve $\mc{K}$. Since all automorphisms of $\mc{K}$ are inner there is a unitary $u\in\bh$ such that $\varphi\vert_{\mc{K}}=\mathrm{ad}(u)\vert_{\mc{K}}$, and since $\mc{K}$ is essential, $\varphi=\mathrm{ad}(u)\vert_{E_m}$ on $E_m$ (in particular, $a$ and $\varphi(a)$ have the same index for $a\in E_m$ Fredholm).
Now $\varphi$ induces an isomorphism $\bar\varphi\colon C(\bb{T})\to C(\bb{T})$ between the two quotients and by Gelfand duality there is a homeomorphism $h\colon\bb{T}\to\bb{T}$ such that $\bar\varphi=h_*$. Now $\mathrm{wind}(h)=\pm 1$ and if $v\in E_m$ is a partial isometry lifting $z\in C(\bb{T})$, then $\varphi(v)$ lifts $h^{-1}\in C(\bb{T})$, and so, by \Cref{prop:fredholm-index-lifts}
$m=\mathrm{ind}_\Phi(v)=\mathrm{ind}_\Phi(\varphi(v))=\mathrm{wind}(h^{-1})\cdot n = \pm n$.
\end{remark}

\begin{definition}\label{def:flip balanced conjugacy}
We say that $[f],[g]\in\mathrm{Sym}^\ast(\bb{N})$ are \emph{balanced conjugate} if there is $[p]\in\mathrm{Sym}^\ast(\bb{N})$ with $\mathrm{ind}[p]=0$ such that $[f]=[p][g][p]^{-1}$. If $[f]$ is balanced conjugate to either $[g]$ or $[g]^{-1}$, we say that they are \emph{flip balanced conjugate}.
\end{definition}

We are now ready to prove \Cref{thm-intro:Toeplitz}.

\begin{theorem}\label{thm:onept-cartans-classification}
Let $\mc{C}$ denote the class of Cartan subalgebras $(D\subset E)$ with $E\in\mc{E}$. Then, the map
\begin{equation}
    \Theta\colon
\mathrm{Sym}^{*}_{\mathrm{ap}}(\mathbb N)
\longrightarrow
\mathcal C,
\qquad
[f]\longmapsto
\bigl(
 C(G_{[f]}^{(0)})
 \subset
 \mathrm{C}_\mathrm{r}^*(G_{[f]})
\bigr),
\end{equation}
has the following properties:
\begin{enumerate}[label=\normalfont{(\roman*)}]
    \item\label{it:flip} $\Theta([f])\cong\Theta([h])$ if and only if $[f]$ and
    $[h]$ are flip balanced conjugate.

    \item\label{it:surj} If $(D\subset E) \in \mathcal{C}$ and $D$ has totally disconnected spectrum,\footnote{The requirement that $D$ has totally disconnected spectrum appears here only to account for the Cartan subalgebras in $E_0$ (cf.\ \Cref{thm:spectrum-rigidity}).} then there is $[f]\in\mathrm{Sym}^\ast_{\mathrm{ap}}(\mathbb{N})$ such that $\Theta([f])\cong(D\subset E)$.
    \item\label{it:index} If $n\coloneqq\mathrm{ind}[f]\in\bb{Z}$, then $\mathrm{C}^\ast_\mathrm{r}(G_{[f]})\cong E_n$.
\end{enumerate}
Thus,  for $n \in \mathbb Z$, the Cartan subalgebras of $E_n$ with spectrum $\mathbb N^{(+)}$ are parametrized by the flip balanced conjugacy classes of $ [f] \in\mathrm{Sym}^{*}_{\mathrm{ap}}(\mathbb N)$ with index $\pm n$.
\end{theorem}

\begin{proof}
If $[f]\in\mathrm{Sym}^{*}_{\mathrm{ap}}(\mathbb N)$,
by Lemma \ref{lem:near-permutation-groupoid-basic-properties} and
Lemma \ref{lem:near-permutation-groupoid-Hausdorff}, the groupoid $G_{[f]}$
is second countable, locally compact, Hausdorff, {\'e}tale and
topologically principal and thus
$\bigl(C(G_{[f]}^{(0)})\subset C_r^*(G_{[f]}) \bigr) $ is a Cartan pair by \cite[Theorem~5.2]{Ren08}. To verify that $C_r^*(G_{[f]}) \in \mc{E}$, consider the open, dense, invariant subset $\mathbb N\subset G_{[f]}^{(0)} $
and its closed invariant complement $\{\infty\}$, which give rise to a short exact sequence of full groupoid $\mathrm{C}^\ast$-algebras 
\begin{equation}
    \begin{tikzcd}
        0\ar[r]&\mathrm{C}^\ast(G_{[f]}\vert_\bb{N})\ar[r]&\mathrm{C}^\ast(G_{[f]})\ar[r]&\mathrm{C}^\ast(G_{[f]}\vert_{\{\infty\}})\ar[r]&0
    \end{tikzcd}
\end{equation}
by \cite[Proposition 10.3.2]{SimSzaWil20}.
Since $G_{[f]}\vert_{\mathbb N}\cong\mathbb N\times\mathbb N $ and $G_{[f]}\vert_{\{\infty\}}\cong\mathbb Z$, we have that $\mathrm{C}^*(\mathbb N\times\mathbb N)\cong\mathcal K$ and $\mathrm{C}^*(\mathbb Z)\cong C(\mathbb T)$ (where under the latter isomorphism $\mathrm{id}_{\bb{T}}$ is identified with the unitary corresponding to $1_{\infty}$), and so
$\mathrm{C}^*(G_{[f]})$ is nuclear as an extension of nuclear $\mathrm{C}^\ast$-algebras. By \cite[Theorems 10.1.4 and 10.1.5]{SimSzaWil20}, $\mathrm{C_r}^*(G_{[f]}) \cong \mathrm{C}^*(G_{[f]})$ and we thus obtain a short exact sequence
\begin{equation}\label{eq:extension0}
    \begin{tikzcd}
        0\ar[r]&\mc{K}\ar[r]&\mathrm{C}^\ast_\mathrm{r}(G_{[f]})\ar[r]& C(\bb{T})\ar[r]&0
    \end{tikzcd}
\end{equation}
which is unital (since $G_{[f]}^{(0)}$ is compact) and essential (since $\bb{N}$ is dense in $G_{[f]}^{(0)}$), thus $\mathrm{C}^\ast_\mathrm{r}(G_{[f]})\in\mc{E}$.

We next compute the index of the extension \eqref{eq:extension0}. Let $f\colon A\to B$
be a representative of $[f]$, where $A\coloneqq \mathrm{dom}(f)$, $B\coloneqq \mathrm{ran}(f)$ are cofinite subsets of $\bb{N}$. Consider the compact open bisection
\begin{equation}
U_f(1,A)
 =
 \{1_\infty\}
 \sqcup
 \{(f(n),n):n\in A\}    
\end{equation}
and note that its indicator function
$v_f\coloneqq \mathbbm{1}_{U_f(1,A)}$ is a partial isometry in $C_c(G_{[f]})\subset C_r^*(G_{[f]})$ which satisfies
\[
v_f^*v_f=\mathbbm{1}_{\mathsf{s}(U_f(1,A))}
\qquad\text{and}\qquad
v_fv_f^*=\mathbbm{1}_{\mathsf{r}(U_f(1,A))}.
\]
Since $\mathsf{s}(U_f(1,A)) =  \{\infty\}\sqcup A$
and $\mathsf{r}(U_f(1,A)) = \{\infty\}\sqcup B$,
we have 
\begin{equation}
1-v_f^*v_f
 =
 \mathbbm{1}_{\mathbb N\setminus A}
\qquad\text{and}\qquad
1-v_fv_f^*
 =
 \mathbbm{1}_{\mathbb N\setminus B}.    
\end{equation}
Both of these projections belong to the ideal $C_r^*(G_{[f]}\vert_{\mathbb N})
 \cong
C_r^*(\mathbb N\times\mathbb N)
 \cong
\mathcal K$
and their ranks are given by 
\begin{equation}
\mathrm{rank}(1-v_f^*v_f)
 =
 |\mathbb N\setminus A|
 \qquad\text{and}\qquad 
 \mathrm{rank}(1-v_fv_f^*)
 =
 |\mathbb N\setminus B|.    
\end{equation}
On $C_c(G_{[f]})$, the quotient map $\pi$ is given by restricting to $G_{[f]}\vert_{\{\infty\}}\cong\mathbb Z$ (cf.\ \cite[Proposition 10.3.2]{SimSzaWil20}) and
thus $\pi(v_f)  =  \mathbbm{1}_{\{1_\infty\}}  \in \mathrm{C}^\ast_\mathrm{r}(\mathbb Z)$ is identified with $\mathrm{id}_\bb{T}$ in $C(\bb{T})$. It follows that 
\begin{equation}
\mathrm{ind}(\mathrm{C}^\ast_\mathrm{r}(G_{[f]})) = \mathrm{ind}_\Phi(v_f)= |\mathbb N\setminus A| - |\mathbb N\setminus B| = \mathrm{ind}[f].    
\end{equation}
Thus, if $n=\operatorname{ind}[f]$, then $C_r^*(G_{[f]})\cong E_{n}.$ This proves \ref{it:index}.

\ref{it:flip}. Suppose first that $[f]$ and $[h]$ are flip balanced conjugate, so let $[p]\in\mathrm{Sym}^\ast(\bb{N})$ be such that $\mathrm{ind}[p]=0$ and  $[h]=[pf^\epsilon p^{-1}]$ where $\epsilon=\pm1$. Since the complements of $\mathrm{dom}(p)$ and $\mathrm{ran}(p)$ have equal cardinality, by considering a bijection between those we can assume without loss of generality that $\mathrm{dom}(p)=\mathrm{ran}(p)=\bb{N}$. Let $\Phi\colon G_{[f]}\to G_{[h]}$
be the map defined as
\begin{equation}
\Phi(m,n)=(p(m),p(n)), \qquad (m,n)\in\mathbb N\times\mathbb N,    
\end{equation}
and
\begin{equation}
\Phi(k_\infty)=(\epsilon\cdot k)_\infty,
\qquad k\in\mathbb Z.    
\end{equation}
It is straightforward to verify that this is an algebraic groupoid isomorphism. To check that it is continuous, it suffices to verify continuity at the elements of $\mathbb Z_\infty$.  Let $k\in\bb{Z}$ and let $U_h(\epsilon k, E)$ be an open neighborhood of $\Phi(k_\infty)=(\epsilon k)_\infty$ for $E\subset \mathbb N $ cofinite. 
We have $[ h^{\epsilon} ]=[p f p^{-1}]$ and therefore $[ h^{\epsilon k} ]=[p f^{ k} p^{-1}]$. Pick a cofinite $F \subset \dom(f^k)\cap p^{-1}(\dom( h^{\epsilon k})\cap E)$ such that $h^{\epsilon k} (p(n)) = p (f^{ k}( n))$ and $p(n) \in E$ for all $n \in F$. Then $\Phi(U_f(k,F)) \subset U_h(\epsilon k, E)$ and thus $\Phi$ is continuous. Similarly, $\Phi^{-1}$ is continuous, hence $\Phi$ is a homeomorphism, i.e.\ $G_{[f]}\cong G_{[h]}$ as topological groupoids, and thus $\Theta([f])\cong\Theta([h])$.

Conversely, if $\Theta([f])\cong\Theta([h])$, then there is an isomorphism of topological groupoids $\Phi\colon G_{[f]}\to G_{[h]}$ by \cite[Proposition~4.15]{Ren08}. As only the unit $\infty$ has non-trivial isotropy in both $G_{[f]}$ and $G_{[h]}$ it must be fixed under $\Phi$, i.e.\ $\Phi(\infty)=\infty$. Consequently, the restriction of $\Phi$ to the remaining units is a permutation $p\colon\mathbb N\to \mathbb N$. For each $m,n\in\mathbb N$, $(m,n)$ is the unique groupoid element with source $n$ and range
$m$. As $\Phi(m,n)$ has source $p(n)$ and range $p(m)$, we have $\Phi(m,n)=(p(m),p(n))$. The restriction of $\Phi$ to the isotropy group at $\infty$ is an automorphism of $\mathbb Z$, and so there is
$\epsilon\in\{1,-1\}$ such that
$\Phi(k_\infty)=(\epsilon k)_\infty$ for all $k \in \mathbb Z$. For a cofinite $E\subset\bb{N}$, we have that
\begin{equation}
\Phi(U_f(1,E))
 =
 \{\epsilon_\infty\}
 \sqcup
 \{(p(f(n)),p(n)):n\in\dom(f)\cap E\},    
\end{equation}
(cf. \eqref{eq:basis-set}) and since $\Phi$ is an isomorphism, $\Phi(U_f(1,E))$ is an open neighborhood of
$\epsilon_\infty$ and so there is a cofinite $E^\prime\subset\bb{N}$ such that $U_h(\epsilon,E^\prime)\subset\Phi(U_f(1,E))$. Then, for every $n\in\dom(h^\epsilon)\cap E^\prime$, we have that $h^\epsilon(n) = p(f(p^{-1}(n)))$ and so  $[p f p^{-1}]=[h^\epsilon]$, i.e.\ $[f]$, $[h]$ are flip balanced conjugate.

\ref{it:surj}. Let $(D\subset E)\in\mathcal C$ where $D$ has totally disconnected spectrum. Following the proof of  \Cref{thm:spectrum-rigidity} up until \textit{Claim 1}, we obtain a  second countable, locally compact, Hausdorff, {\'e}tale, topologically principal groupoid $G$ together with a locally compact, Hausdorff twist $\Sigma$ over $G$, such that 
\begin{equation}
        (D\subset E)  \cong\bigl(  C(G^{(0)}) \subset C_r^*(G,\Sigma) \bigr)
\end{equation}
with $G^{(0)} = \mathbb N^{(+)}$ and such that the open dense set $\bb{N}\subset G^{(0)}$ is invariant and the ideal $\mathcal{K}\trianglelefteq E$ is identified with $\mathrm{C}^\ast_\mathrm{r}(G\vert_\bb{N},\Sigma\vert_\bb{N})$. Thus $G\vert_{\bb{N}}\cong \bb{N}\times\bb{N}$ (as topological groupoids) and $\Sigma\vert_{\bb{N}}$ is trivial as a twist over $G\vert_{\bb{N}}$. Also, $\mathrm{C}^\ast_\mathrm{r}(G\vert_{\{\infty\}},\Sigma\vert_{\{\infty\}})\cong C(\bb{T})$, and by the second part of \Cref{lem:twisted-groupoid-abelian-C*alg} (note that any surjection to a point obviously admits a section), $\Sigma\vert_{\{\infty\}}$ is trivial. Thus $G\vert_{\{\infty\}}$ is an abelian group with group $\mathrm{C}^\ast$-algebra $C(\mathbb T)$ and consequently, $G\vert_{\{\infty\}}\cong \mathbb Z$ as topological groups by Pontryagin duality and \cite[Theorem~1]{Scheinberg74}. In particular, algebraically $G$ is isomorphic to $(\mathbb N\times\mathbb N)\sqcup\mathbb Z_\infty$, where $\mathbb Z_\infty \cong \mathbb Z$.

As for the topology on $G$, the subgroupoid $G\vert_\mathbb{N}$ is open in $G$ since $\bb{N}$ is open in $\bb{N}^{(+)}$, and discrete (as already noted). Choose an open bisection $V\subset G$ containing $1_\infty$. Since $G$ is {\'e}tale, $\mathsf{s}(V)$ and $\mathsf{r}(V)$ are open neighborhoods of $\infty$ in $\bb{N}^{(+)}$ and thus $ \mathsf{s}(V)=A\sqcup\{\infty\}$ and $\mathsf{r}(V)=B\sqcup\{\infty\}$ for $A,B\subset\mathbb N$ cofinite. Since $G\vert_{\bb{N}}\cong \bb{N}\times\bb{N}$, there is a bijection $ f\colon A\to B$ such that
\begin{equation}
V =\{1_\infty\} \sqcup \{(f(n),n):n\in A\}.    
\end{equation}
Let $k\in\mathbb Z$ and let $W\subset G$ be an open neighborhood of $k_\infty$. Note that $V^k$ also is an open neighborhood of $k_\infty$, and $V^k = \{k_\infty\} \sqcup \{(f^k(n),n):n\in E\}$ for some cofinite $E \subset \mathbb N$. Then $W \cap V^k$ has the form $\{k_\infty\} \sqcup \{(f^k(n),n):n\in E^\prime\}$ for a cofinite $E^\prime \subset \mathbb N$, hence the sets
\begin{equation}
\{k_\infty\} \sqcup \{(f^k(n),n):n\in\dom(f^k)\cap F\},    
\end{equation}
where $F\subset\mathbb N$ is cofinite, form a neighborhood basis at $k_\infty$. Therefore the topology of $G$ agrees with the topology of $G_{[f]}$ and thus $G\cong G_{[f]}.$ Since $G$ is Hausdorff, \Cref{lem:near-permutation-groupoid-Hausdorff} implies that $[f]\in\mathrm{Sym}^{*}_{\mathrm{ap}}(\mathbb N)$, and finally, \Cref{lem:one-point-groupoid-twist-trivial} implies that $\Sigma$ is trivial, thus
\begin{equation}
    (D\subset E) \cong  \bigl(  C(G_{[f]}^{(0)})  \subset  C_r^*(G_{[f]})  \bigr)  =  \Theta([f]).    
\end{equation}
\end{proof}

With \Cref{thm:onept-cartans-classification} at hand we can now deduce the existence of uncountably many pairwise non-conjugate Cartan sub-$\mathrm{C}^\ast$-algebras; cf.\ \Cref{cor-intro:Toeplitz-alot}.

\begin{corollary}\label{cor:manycartans}
Any $E\in\mathcal{E}$ has uncountably many pairwise non-conjugate Cartan subalgebras with spectrum $\mathbb{N}^{(+)}$.
\end{corollary}

\begin{proof}
Let $k := \vert \mathrm{ind}(E)\vert  \in \mathbb N$. By \Cref{thm:onept-cartans-classification} and since $E_n\cong E_{-n}$ for all $n\in\bb{Z}$, it suffices to construct uncountably many flip balanced conjugacy classes of aperiodic near symmetries whose index has absolute value $k$. Write $\bb{N}$ as the disjoint union $\bigsqcup_{i=0}^k R_i$ where each $R_i$ is infinite and enumerated as $R_i = \{r_{i,0},r_{i,1},\dots\}$ (e.g.\ take $R_i=\{n\in\bb{N}: n\equiv i\mod k+1\}$ for $0\le i\le k$).  Let $S\subset\mathbb N_{\ge1}$ be infinite and write $R_0=\bigsqcup_{\ell\in S}C_\ell$ where $C_\ell$ are subsets with $|C_\ell|=\ell$ for every $\ell\in S$. Let $\varrho\colon R_0\to R_0$ be a bijection that cyclically permutes the elements of each $C_\ell$, and set
\begin{equation}
f_S\colon\mathbb N\to
\mathbb N\setminus\{r_{1,0},\ldots,r_{k,0}\}    
\end{equation}
as
\begin{equation}
f_S(r_{i,j})\coloneqq\begin{cases}r_{i,j+1},&\quad j\in\bb{N},\; 1\le i\le k\\ \varrho(r_{0,j}),&\quad j\in\bb{N}, \; i=0. \end{cases}
\end{equation}
Then $\mathrm{dom}(f_S)=\bb{N}$ and $\mathrm{ran}(f_S)=\bb{N}\setminus\{r_{1,0},\dots,r_{k,0}\}$ so $|\mathrm{ind}[f_S]|=k$, and $f_S$ has one cycle of length $\ell$ for each $\ell\in S$ and no other cycles (and in particular $[f_S]\in\mathrm{Sym}^\ast_{\mathrm{ap}}(\bb{N})$).

Let $S,T\subset\bb{N}$ be infinite such that $[f_S]$ and $[f_T]$ are flip balanced conjugate, i.e.\ there is a $p\in\mathrm{Sym}(\bb{N})$ and $\epsilon=\pm1$ such that $f_S=pf_T^\epsilon p^{-1}$ on a cofinite subset of $\bb{N}$.
Conjugating by a permutation and (possibly) taking the inverse does not affect lengths of finite cycles, and so by construction $S\triangle T$ must be finite. Clearly however, there is an uncountable collection of infinite subsets of $\bb{N}$ with infinite pairwise symmetric difference, and the proof is complete by taking their induced near symmetries.
\end{proof}

\end{document}